\documentclass[12pt]{article}

\usepackage[margin=1in]{geometry}
\usepackage{amsmath,amssymb,amsfonts,amsthm,mathrsfs}
\usepackage{natbib}
\usepackage[colorlinks=true,citecolor=blue,linkcolor=blue,urlcolor=blue]{hyperref}

\newtheorem{theorem}{Theorem}
\newtheorem{lemma}{Lemma}

\newtheorem{proposition}{Proposition}
\theoremstyle{definition}
\newtheorem{definition}{Definition}

\numberwithin{equation}{section}

\newcommand{\iid}{\overset{\mathrm{iid}}{\sim}}
\newcommand{\mixspace}{\mathscr P(\mathbb R)\times(0,\infty)}
\providecommand{\widebar}{\overline}

\title{Posterior consistency of infinite Gaussian mixtures with Kullback--Leibler support}
\author{Nicola Bariletto\thanks{Department of Statistics and Data Science, The University of Texas at Austin.}
\and Stephen G. Walker\thanks{School of Mathematics, Statistics and Actuarial Science, University of Kent.}}
\date{}

\begin{document}

\maketitle

\begin{abstract}
We provide novel posterior consistency results for infinite Gaussian location mixtures. Starting from Schwartz's result that the posterior is weakly consistent under prior Kullback--Leibler support, we investigate what else is needed for Hellinger consistency. Since inconsistency requires the posterior to support oscillatory densities that track the data, we introduce the concept of a ``Bayesian sieve,'' namely a sequence of sets on which the posterior concentrates and where data tracking is ruled out. With infinite mixtures, a Bayesian sieve arises naturally if the posterior rules out fast-vanishing scale values, which is shown to hold under two popular choices: a conjugate prior on the scale, with no restriction on the mixing distribution prior, and a conditionally conjugate prior on the mixing distribution, with no restriction on the scale prior. As a result, our analysis reveals that none of the usually imposed prior restrictions is generally necessary.
\end{abstract}

\noindent\textbf{Keywords:} Bayesian nonparametrics, Bayesian sieve, density estimation, Dirichlet process, Hellinger distance, Schwartz's theorem, weak convergence.

\section{Introduction}

In this article, we provide a new perspective on the Hellinger consistency of posterior distributions, with a focus on the most widely used Bayesian nonparametric density estimation procedure: the infinite Gaussian location mixture model. For this class, equipped with a conditionally conjugate prior either on the common scale parameter or on the mixing distribution, our analysis leads to the following, for now informal, result (see Theorems~\ref{thm:mixture_consistency_gamma}, \ref{thm:mixture_consistency_conjugate} and~\ref{thm:mixture_consistency_sota} for formal versions).\vspace{0.25cm}

\noindent \textbf{Theorem.} \textit{If the data-generating density lies in the Kullback--Leibler support of the prior, as verified via standard techniques, then the posterior distribution is Hellinger consistent.}\vspace{0.25cm}

This result has several noteworthy implications. First, prior dependence between the scale parameter and the mixing distribution is allowed, covering the fully conjugate prior specification that is often used in practice. Second, with a conjugate prior on the scale parameter, the result implies consistency without any restriction on the prior for the mixing measure, allowing for arbitrarily heavy-tailed prior guesses. Third, with a conditionally conjugate prior on the mixing distribution---that is, using an appropriately parametrized Gaussian centering mixing measure---consistency follows under no assumptions on the full-support scale parameter prior, which may have arbitrary tails. These features set our results apart from any of the previous state-of-the-art analogues \citep{ghosal1999posterior,lijoi2005consistency,ghosal2017fundamentals}, which require restrictions on all of the above aspects of the model.

Our route to these conclusions, which impose no assumptions beyond those routinely used to verify Kullback--Leibler (KL) support \citep{wu2008kullback}, is centered on the concept of a Bayesian sieve: a sequence of sets of densities on which the posterior concentrates and that cannot track the empirical distribution through oscillatory likelihood peaks at the data. It should be noted that sieves have long been used in Bayesian consistency theory, but always as sets of high \emph{prior} mass with controlled complexity \citep{ghosal1999posterior,barron1999consistency,ghosal2017fundamentals}; instead, sieves selected by the \emph{posterior}, which is what Bayesian sieves embody, have received much less attention. Here, focusing on this second notion of sieve, for general density models we will show that, as long as the data-generating density $p_0$ lies in the KL support of the prior, Hellinger consistency at $p_0$ follows as soon as a Bayesian sieve is identified; importantly, this can lead to sharper consistency analyses for popular nonparametric models, for instance requiring nothing more than KL support with popular prior specifications for infinite Gaussian mixtures.

From a historical perspective, an early fundamental result in Bayesian consistency theory is due to \cite{schwartz1965bayes}. Schwartz proved that, as long as the data-generating distribution $P_0$ (with density $p_0$) lies in the KL support of the prior $\Pi$ (defined rigorously in Section~\ref{sec:notation}), the posterior distribution $\Pi(\cdot \mid X_{1:n})$ given $X_{1:n}:=(X_1,\ldots,X_n)$, with $X_1,\ldots,X_n\iid P_0$, places vanishing mass outside any set $U$ that can be suitably tested against $P_0$ \citep[see also][]{barron1988exponential}. Since Schwartz's breakthrough, KL support and refinements thereof \citep{ghosal2000convergence} have been treated as minimal well-specification requirements, while major efforts have been devoted to devising additional conditions that ensure the existence of suitable tests for meaningful sets $U$; for density estimation purposes, these sets usually correspond to arbitrarily small neighborhoods of $p_0$ in the $L_1$ or, equivalently, Hellinger metric. The predominant approach to constructing such tests, pioneered by \cite{barron1999consistency} and \cite{ghosal1999posterior}, is to ensure the existence of two disjoint sets of densities $\mathcal P_{n,1}$ and $\mathcal P_{n,2}$, where $\mathcal P_{n,1}$ grows slowly enough in complexity (as measured by suitable notions of entropy) and $\Pi(\mathcal P_{n,2})$ decays to $0$ exponentially fast in $n$. A different but related approach is due to \cite{walker2004newapproaches}, requiring the prior masses of the elements of a covering of the model by Hellinger balls, raised to a fractional power, to be summable. A more thorough review of these ideas, which we collectively refer to as \emph{prior entropy approaches}, is carried out in Section~\ref{sec:weak_consistency}.

In this paper, we approach Hellinger consistency from a different perspective. Our starting point is the following consequence of Schwartz's theorem: the posterior distribution is \emph{weakly consistent} at any density in the KL support of the prior, in the sense that it asymptotically accumulates in any weak neighborhood $U$ of $P_0$ (see Section~\ref{sec:notation} for formal definitions). This universality of weak consistency raises a natural question in the context of density estimation: under KL support, what else is needed for posterior concentration in weak neighborhoods to translate into concentration in Hellinger neighborhoods?

Recent literature \citep{walker2005data,chae2017consistency,bariletto2025identifiability,bariletto2026geometry} has linked the failure of Hellinger consistency to the presence of oscillating densities receiving persistent posterior support. The intuition behind this phenomenon is that, for a sequence of probability distributions to converge weakly to the true distribution but not in the stronger Hellinger sense, the associated densities must oscillate around the true density with increasing frequency. Moreover, for such densities to receive posterior support, they need to achieve a high likelihood, which is only possible if their peaks roughly coincide with the locations of the data. With this intuition in mind, infinite Gaussian mixtures arise as a natural candidate model in which this kind of data tracking is a plausible concern, since the model contains densities that can place a sharp peak at each data point. Intuitively, this makes them a worst-case scenario for data tracking among commonly used nonparametric models: if inconsistency under KL support were to arise for any of them, it would plausibly arise in infinite Gaussian mixtures. 

In light of these observations, we propose to frame Hellinger posterior consistency through the following question: taking Schwartz's weak consistency result as a starting point, does the sequence of posterior distributions $\Pi(\cdot\mid X_{1:n})$ asymptotically concentrate on a sequence of sets $\mathcal P_n$ (the Bayesian sieve) whose members avoid the problematic oscillatory behavior? The ultimate goal is to demonstrate the power of this approach on the infinite Gaussian mixture case, where it will enable us to show, by means of arguments based on a naturally arising Bayesian sieve, that Hellinger consistency holds under standard priors including $p_0$ in the KL support.

\subsection{Plan of the paper}

After introducing notation (Section~\ref{sec:notation}), we present our results for infinite Gaussian location mixture models in Section~\ref{sec:mixtures}. This class is a cornerstone of Bayesian nonparametric density estimation \citep{ferguson1983bayesian,lo1984class}, and within it, density peaks arise naturally and make the question of Hellinger consistency a delicate one. The problem was first successfully addressed by \cite{ghosal1999posterior} for mixtures driven by a Dirichlet process prior \citep{ferguson1973bayesian}, later refined by \cite{lijoi2005consistency} and \cite{tokdar2006posterior}, and more recently extended to the multivariate setting \citep{wu2010l1} and to non-Gaussian kernel choices \citep[Theorem 7.15]{ghosal2017fundamentals}. Our results show that the posterior concentrates on a sieve of mixture densities whose likelihood ratio is suitably controlled, which in turn leads to Hellinger posterior consistency, as soon as it does not support scale parameter values that vanish too fast. 

We then verify that this is the case under two popular modeling choices, each of which places a conditionally conjugate prior on either the scale parameter or the mixing distribution. These two cases can also be combined so that both $\sigma$ and $F$ have a conditionally conjugate prior, a setting that leads to conjugacy-based tractable computation \citep[e.g., see][]{muller2015bayesian} and is covered by both of the previous results. Taken together, these findings show that the conditions on which existing results rely---a product-form prior, light tails of the prior expected mixing measure, and an exponentially small prior probability of small scale parameters---are not necessary for consistency. More interestingly from a conceptual standpoint, this is directly attributable to our approach: whereas previous techniques obtain Hellinger consistency by ensuring prior concentration on low-complexity sets, our strategy leverages a sieve that is naturally selected by the posterior and on which Hellinger consistency is ensured by controlled density peaks at the data.

In Sections~\ref{sec:weak_consistency} and~\ref{sec:bayesian_sieve}, we take a step back and present the abstract theory behind these results. We first examine the immediate consequences of Schwartz's weak consistency result (Section~\ref{sec:weak_consistency}), and then explore our new framing of Hellinger consistency for general models (Section~\ref{sec:bayesian_sieve}). Theorem~\ref{thm:abstract_bayesian_sieve} formalizes the Bayesian sieve argument outlined above, requiring the largest likelihood ratio over the sieve not to grow exponentially in $n$. The expression ``Bayesian sieve'' is motivated by the analogy with sieves in maximum likelihood estimation, where optimization is restricted to growing sets of densities that preserve the good behavior of the estimator \citep{grenander1981abstract,geman1982nonparametric,shen1994convergence,wong1995probability,birge1998minimum}. We also connect our abstract result to fractional posteriors \citep{walker2001} and to existing approaches to nonparametric consistency, in particular by reframing it in terms of Schwartz-type generalized likelihood ratio tests \citep{schwartz1965bayes,barron1988exponential}.
Section~\ref{sec:discussion} concludes with a discussion. All proofs are deferred to the Supplement.

\section{Notation}\label{sec:notation}

Let $\mathcal X:=\mathbb R^d$ for some $d\in\mathbb N$, endowed with its Borel $\sigma$-algebra and the Lebesgue measure $\mu$; when we discuss infinite Gaussian mixtures, $d=1$ is tacitly understood. We denote by $\mathscr P(\mathcal X)$ the space of Borel probability measures on $\mathcal X$, endowed with the topology of weak convergence and the corresponding Borel $\sigma$-algebra. A weak neighborhood of $P\in\mathscr P(\mathcal X)$ is any subset of $\mathscr P(\mathcal X)$ containing a weakly open set that contains $P$, and $d_w:\mathscr P(\mathcal X)\times \mathscr P(\mathcal X)\to[0,\infty)$ denotes a distance on $\mathscr P(\mathcal X)$ metrizing weak convergence (e.g., the L\'evy--Prokhorov metric). By a density we always mean a probability density with respect to $\mu$, and we use lowercase letters for densities and the corresponding uppercase letters for the associated probability measures, i.e., $P(\mathrm dx)=p(x)\mu(\mathrm dx)$.

The data $X_1,X_2,\ldots$ are independent and identically distributed according to $P_0\in\mathscr P(\mathcal X)$, with density $p_0$, and $X_{1:n}:=(X_1,\ldots,X_n)$. For $k\in\mathbb N\cup\{\infty\}$, $P_0^k$ denotes the $k$-fold product of $P_0$ with itself. For any density $p$, the likelihood ratio of $p$ with respect to $p_0$ is $R_n(p):=\prod_{i=1}^n p(X_i)/p_0(X_i)$, which is well defined on the event that $p_0(X_i)>0$ for all $i\in\mathbb N$ (of $P_0^\infty$-probability one). For $y\in\mathbb R$, $y_-:=\max\{-y,0\}$, and $\delta_x$ denotes the Dirac measure at $x\in\mathcal X$. $\mathrm{Gamma}(a,b)$ denotes the Gamma distribution with shape $a>0$ and rate $b>0$, i.e., with density $\lambda\mapsto b^a\lambda^{a-1}e^{-b\lambda}/\Gamma(a)$ on $(0,\infty)$. Moreover, we write $\hat F_n:=n^{-1}\sum_{i=1}^n\delta_{X_i}$ for the empirical distribution based on $X_{1:n}$.

The density model $\mathcal P$ is a set of densities, endowed with a $\sigma$-algebra such that the map $(x,p)\mapsto p(x)$ is jointly measurable, and the prior $\Pi$ is a probability measure on $\mathcal P$; all sets of densities considered below are tacitly assumed to be measurable. The posterior distribution is given by
\begin{equation}\label{eq:posterior}
    \Pi(\mathcal S\mid X_{1:n}):=\frac{\int_{\mathcal S}\prod_{i=1}^n p(X_i)\Pi(\mathrm dp)}{\int_{\mathcal P}\prod_{i=1}^n p(X_i)\Pi(\mathrm dp)}\equiv \frac{\int_{\mathcal S}R_n(p)\Pi(\mathrm dp)}{\int_{\mathcal P}R_n(p)\Pi(\mathrm dp)},
\end{equation}
where the last equivalence is well defined whenever the denominator lies in $(0,\infty)$; this is the case for all $n\in\mathbb N$, $P_0^\infty$-almost surely, whenever $p_0$ lies in the KL support of $\Pi$ (see the upcoming definition of KL support and Lemma~\ref{lem:denominator} in the Supplement).

The Hellinger distance and the KL divergence between two densities $p_1$ and $p_2$ are $h^2(p_1,p_2):=\int_{\mathcal X}(p_1^{1/2}(x)-p_2^{1/2}(x))^2\mu(\mathrm dx)$ and  $\mathrm{KL}(p_1,p_2):=\int_{\mathcal X}\log(p_1(x)/p_2(x))p_1(x)\,\mu(\mathrm dx).$ We say that $p_0$ is in the \emph{KL support} of $\Pi$ if $\Pi(B_\eta)>0$ for all $\eta>0$, where $B_\eta:=\{p\in\mathcal P:\mathrm{KL}(p_0,p)<\eta\}$. Given a metric $\mathcal D$ between densities (or between the associated probability measures), the posterior is \emph{$\mathcal D$-consistent} at $p_0$ if, for all $\varepsilon>0$, $\lim_{n\to\infty}\Pi(\{p\in\mathcal P:\mathcal D(p,p_0)\ge\varepsilon\}\mid X_{1:n})=0$
$P_0^\infty$-almost surely. We speak of \emph{Hellinger consistency} when $\mathcal D=h$ and of \emph{weak consistency} when $\mathcal D=d_w$, the latter being equivalent to $\lim_{n\to\infty}\Pi(\{p\in\mathcal P:P\in U^c\}\mid X_{1:n})=0$ $P_0^\infty$-almost surely for every weak neighborhood $U$ of $P_0$. For $\mathcal S\subseteq\mathcal P$, a metric $\mathcal D$ and $\varepsilon>0$, $N(\varepsilon,\mathcal S,\mathcal D)$ denotes the $\varepsilon$-covering number of $\mathcal S$ under $\mathcal D$, i.e., the minimum number of $\mathcal D$-balls of radius $\varepsilon$ needed to cover $\mathcal S$.

Let $\phi_\sigma(x):=(2\pi\sigma^2)^{-1/2}\exp(-x^2/2\sigma^2)$, $x\in\mathbb R$, denote the univariate Gaussian density kernel with scale $\sigma>0$. We also denote by $N(m,\sigma^2)$ the Gaussian distribution with density $x\mapsto\phi_\sigma(x -m)$, where $m\in\mathbb R$. For $F\in\mathscr P(\mathbb R)$ and $\sigma>0$, let
$p_{F,\sigma}(x):=\int_{\mathbb R}\phi_\sigma(x-z)F(\mathrm dz)$ for all $ x\in\mathbb R.$
An \emph{infinite Gaussian location mixture model} is the class $\mathcal P=\{p_{F,\sigma}:F\in\mathscr P(\mathbb R),\,\sigma>0\}$. With a slight abuse of notation, when we analyse this model we place the prior $\Pi(\mathrm dF,\mathrm d\sigma)$ directly on $\mixspace$ (endowed with the product Borel $\sigma$-algebra), with the understanding that it induces a prior on $\mathcal P$ through the map $(F,\sigma)\mapsto p_{F,\sigma}$; accordingly, the posterior is also written as a probability measure on $\mixspace$. We denote by $\widebar F(\cdot):=\int_{\mixspace}F(\cdot)\,\Pi(\mathrm dF,\mathrm d\sigma)$ the prior centering mixing measure. A popular prior specification for $F$ relies on the Dirichlet process \citep{ferguson1973bayesian}: according to Ferguson's original construction, we write $F\sim \mathrm{DP}(\alpha,\widebar F)$, where $\alpha>0$ and $\widebar F\in\mathscr P(\mathbb R)$, to mean that $(F(A_1),\ldots,F(A_k))$ has Dirichlet distribution with parameter vector $(\alpha \widebar F(A_1),\ldots,\alpha \widebar F(A_k))$ for any finite measurable partition $\{A_1,\ldots,A_k\}$ of $\mathbb R$; see \cite{lijoi2026ferguson} for a recent overview.

\section{Infinite Gaussian location mixture models}\label{sec:mixtures}

We begin by presenting results for the infinite Gaussian location mixture model, focusing on $d=1$; the general theory behind these results is developed in Sections~\ref{sec:weak_consistency} and~\ref{sec:bayesian_sieve}. This class, which was formally introduced in Section~\ref{sec:notation}, represents a natural infinite-dimensional counterpart to finite mixture models \citep{mclachlan2000finite,fraley2002model}. It is perhaps the most popular choice in Bayesian nonparametric density estimation, where $F$ is usually modeled as a discrete mixing distribution of the form $F=\sum_{k\in\mathbb N}w_k\delta_{m_k}$, for a sequence $(w_k)_{k\in\mathbb N}$ of random positive convex weights and another sequence of random locations $(m_k)_{k\in\mathbb N}$; nevertheless, unless otherwise specified, we keep our treatment general and do not assume discreteness of $F$ under the prior. The popularity of this class is due to its high degree of expressiveness---for instance, the set of countably supported Gaussian location mixtures is Hellinger-dense in the space of all $\mu$-dominated probability measures---and to the rich latent structure implied by $F$ \citep{Nguyen-13,bariletto2026convergence}.

Before presenting a general result, we state its consequences for two modeling choices that are particularly relevant in practice. In both, one component of the prior is specified in a conditionally conjugate fashion, while the prior on the other component is left unrestricted. The first concerns the precision parameter $\sigma^{-2}$.

\begin{theorem}\label{thm:mixture_consistency_gamma}
    Consider an infinite Gaussian location mixture model in which the marginal prior for the precision parameter is $\sigma^{-2}\sim \mathrm{Gamma}(a,b)$, with $a,b>0$, and the conditional prior for $F$ given $\sigma$ is arbitrary. If $p_0$ is in the KL support of $\Pi$ and $\int_{\mathbb R}\log(1+|x|)P_0(\mathrm dx)<\infty$, then the posterior is Hellinger consistent at $p_0$.
\end{theorem}

That is, under the popular conjugate inverse-Gamma prior for $\sigma^2$, the posterior distribution is consistent at any $p_0$ in the KL support of the prior with a finite logarithmic moment (a very mild tail condition that is implied by standard sufficient conditions for KL support; see the discussion after Theorem~\ref{thm:consistency_mixtures_general}). Theorem~\ref{thm:mixture_consistency_gamma} thus shows that, under the most common prior specification for the bandwidth parameter, infinite Gaussian location mixtures can be treated as a universally consistent estimator for densities in the prior KL support. Notice that no requirement is placed either on the marginal prior for the mixing measure $F$ or on the prior dependence between $F$ and $\sigma$. Both features are new relative to existing results, where the prior expectation of $F$ is usually constrained in its tails and $\Pi$ is assumed to be of product form; a detailed comparison with these results is provided after Theorem~\ref{thm:consistency_mixtures_general} below. Relaxing the first constraint is useful, for instance, when modeling data whose distribution displays non-negligible mass, in the form of small clusters, far away from the bulk: a heavy-tailed prior guess for $F$ then helps estimate the density in such regions by placing mixture atoms in the tails, without distorting density estimation in the bulk.

On the other hand, a dependent prior for $(F,\sigma)$ is essentially the routine choice, especially when fast and simple computation via conditional conjugacy is desired. While the following remarks apply to much wider classes of random measure priors \citep{lijoi2010models}, let us focus for simplicity on the standard choice to model $F$ with a Dirichlet process prior. It is well known that both marginal and conditional Markov Chain Monte Carlo algorithms have closed-form Gibbs updates if the prior $(F,\sigma)\sim \Pi$ is such that
\begin{equation}\label{eq:conjugate_prior}
    \sigma^{-2} \sim \mathrm{Gamma}(a,b), \qquad F\mid \sigma \sim \mathrm{DP}\left(\alpha,\,N\!\left(\mu_0, \frac{\sigma^2}{\kappa_0}\right)\right) 
\end{equation}
for some $a,b,\alpha,\kappa_0>0$ and $\mu_0\in\mathbb R$ \citep{neal2000markov}. Clearly, this prior specification induces dependence between $F$ and $\sigma$, which is handled by Theorem~\ref{thm:mixture_consistency_gamma} but not covered by existing results, all of which require $\Pi$ to be of independent product form \citep{ghosal1999posterior,lijoi2005consistency}.

The second modeling choice is obtained by retaining the conditionally conjugate specification of $F$ in \eqref{eq:conjugate_prior}, while leaving the prior for $\sigma^{-2}$ unrestricted.

\begin{theorem}\label{thm:mixture_consistency_conjugate}
    Consider an infinite Gaussian location mixture model with prior $\Pi$ specified as $\sigma^{-2} \sim \nu$, $ F\mid \sigma \sim \mathrm{DP}(\alpha,\,N(\mu_0, \sigma^2/\kappa_0)),$
    where $\alpha,\kappa_0>0$, $\mu_0\in\mathbb R$, and $\nu$ is any probability measure with full support on $(0,\infty)$. If $p_0$ is in the KL support of $\Pi$ and $\int_{\mathbb R}\log(1+|x|)P_0(\mathrm dx)<\infty$, then the posterior is Hellinger consistent at $p_0$.
\end{theorem}

That is, under the conditionally conjugate specification for $F$, no tail condition is needed on the marginal prior for $\sigma^{-2}$, which may be, for instance, arbitrarily heavy-tailed.
We emphasize that the choice of a Dirichlet process prior plays no special role in Theorem~\ref{thm:mixture_consistency_conjugate}. The proof only uses the representation of the marginal likelihood as a mixture over partitions of the observations, with mixing weights given by the exchangeable partition probability function (EPPF) of the random partition induced by the allocation of the observations to distinct Gaussian components. This representation remains valid whenever $F$ is assigned a proper homogeneous species sampling prior with centering measure $N(\mu_0,\sigma^2/\kappa_0)$, whereby the corresponding EPPF does not depend on $\sigma$ and the distinct atoms are independent of the partition and independently drawn from $N(\mu_0,\sigma^2/\kappa_0)$ \citep{lijoi2010models}.

Theorems~\ref{thm:mixture_consistency_gamma} and~\ref{thm:mixture_consistency_conjugate} complement each other. Existing results on the Hellinger consistency of infinite Gaussian location mixtures impose conditions on both components of the prior: prior independence between $F$ and $\sigma$ and light tails of the prior centering measure $\widebar F$, on the one hand, and an exponentially small prior probability of small values of $\sigma$, i.e., a light-tailed prior for $\sigma^{-2}$, on the other (see the discussion after Theorem~\ref{thm:consistency_mixtures_general}). Theorem~\ref{thm:mixture_consistency_gamma} shows that, when the prior for $\sigma^{-2}$ is conjugate, the conditions on $F$ can be dropped; Theorem~\ref{thm:mixture_consistency_conjugate} shows that, when the prior for $F$ is conditionally conjugate, the conditions on $\sigma^{-2}$ can be dropped. In this sense, both sets of conditions appear to be by-products of the prior entropy approach, rather than genuine requirements for posterior consistency. Our alternative view of consistency circumvents them by focusing on where the posterior naturally concentrates, as we now explain.

Both Theorems~\ref{thm:mixture_consistency_gamma} and \ref{thm:mixture_consistency_conjugate} follow from a more general result. As a first step, we introduce the following concept related to posterior behavior in infinite Gaussian location mixtures.

\begin{definition}\label{def:post_sigma}
   Consider an infinite Gaussian location mixture and let $(\underline{\sigma}_n)_{n\in\mathbb N}\in(0,1)^\mathbb N$. The posterior distribution is \emph{$\underline{\sigma}_n$-concentrating} if
    $$
    \lim_{n\to\infty}\Pi(\{(F,\sigma)\in\mixspace: \sigma<\underline{\sigma}_n\} \mid X_{1:n})=0
    $$
    $P_0^\infty$-almost surely.
\end{definition}

In words, the posterior is $\underline{\sigma}_n$-concentrating if it does not support, asymptotically, values of the bandwidth parameter decreasing to $0$ faster than $\underline{\sigma}_n$. Small values of $\sigma$ are responsible for spikes in Gaussian mixture densities and may therefore lead to the kind of oscillatory data tracking that, as discussed in Section~\ref{sec:weak_consistency}, prevents Hellinger consistency; in fact, we will see in Proposition~\ref{pro:consistency_sigma_bounded} that, if the prior (hence the posterior) features a positive lower bound on $\sigma$, then the posterior is automatically consistent at any density in the KL support of that prior. Intuitively, Definition~\ref{def:post_sigma} relaxes the positive lower bound condition to a more flexible decreasing sequence.

As the next theorem shows, a $\underline{\sigma}_n$-concentrating posterior, for a suitable choice of the sequence $(\underline{\sigma}_n)_{n\in\mathbb N}$, ensures Hellinger consistency.

\begin{theorem}\label{thm:consistency_mixtures_general}
    Consider an infinite Gaussian location mixture model with $\underline{\sigma}_n$-concentrating posterior, where $\underline{\sigma}_n\ge cn^{-r}$ for some $c>0$, $r\in(0,1)$ and all large $n\in\mathbb N$. If $p_0$ is in the KL support of $\Pi$ and $\int_{\mathbb R}\log(1+|x|)P_0(\mathrm dx)<\infty$, then the posterior is Hellinger consistent at $p_0$. In particular, under the same conditions on $p_0$, Hellinger consistency holds if
    \begin{equation}\label{eq:prior_sigma}
        \Pi(\{(F,\sigma)\in\mixspace : \sigma< c_1n^{-r}\})\le c_2e^{-c_3n}
    \end{equation}
    for some $c_1,c_2,c_3>0$, $r\in(0,1)$ and all large $n\in\mathbb N$.
\end{theorem}

Underlying Theorem~\ref{thm:consistency_mixtures_general} is the fact that, under the stated assumptions, the posterior concentrates on a Bayesian sieve, a concept formally introduced in Section~\ref{sec:bayesian_sieve}, of the form  $\{p_{F,\sigma} : F\in\mathscr P(\mathbb R), \,\sigma\in[\underline{\sigma}_n, \overline{\sigma}]\}$ for some $\overline{\sigma}>1$; see Theorem~\ref{thm:mixture_consistency_truncated} for a precise statement of this observation.

Three further aspects of Theorem~\ref{thm:consistency_mixtures_general} are worth discussing. First, beyond the global requirement of KL support, no additional condition is imposed on the marginal prior for $F$; in particular, no tail requirement is placed on the prior expected mixing measure $\widebar F$. This is unlike existing approaches, which require either sub-Gaussian tails \citep{ghosal1999posterior,ghosal2017fundamentals} or at least a finite first moment for $\widebar F$ \citep{lijoi2005consistency}. Such requirements are avoided because our analysis does not operate at the level of the prior, so no entropy conditions are needed for the sets of densities on which the prior places most of its mass (cf.\ condition~\eqref{eq:prior_entropy} below). Instead, our approach is based on sets---the Bayesian sieve---on which the posterior ends up concentrating and for which no constraints on $\widebar F$ arise. Similar considerations apply to the fact that our techniques, unlike previous ones, do not require prior independence between $F$ and $\sigma$.

Second, consider the condition on the marginal posterior distribution of $\sigma$. Because our theory builds on Bayesian sieves, a concept defined purely at the level of the posterior, the fundamental requirement is that mixture densities with $\sigma< cn^{-r}$ receive vanishing posterior mass for some $c>0$ and $r\in(0,1)$, since a Bayesian sieve can be identified on the complement of that set (see Theorem~\ref{thm:mixture_consistency_truncated} below). It is instructive to note that this worst-case scaling of $\underline{\sigma}_n$ matches the classical conditions for Hellinger consistency of the Gaussian kernel density estimator (KDE)
$$\hat p_n(x):= \frac{1}{n}\sum_{i=1}^n \phi_{\sigma_n}(x-X_i)$$
with vanishing bandwidth sequence $(\sigma_n)_{n\in\mathbb N}$. These conditions boil down to $\lim_{n\to\infty}n\sigma_n=\infty$ \citep{devroye1985note,devroye2001combinatorial}, which is satisfied if $\sigma_n=\underline{\sigma}_n\ge cn^{-r}$ as in Theorem~\ref{thm:consistency_mixtures_general}. Intuitively, $\hat p_n$ may be seen as the worst possible instance of oscillatory data tracking for Gaussian location mixtures: $\hat p_n \equiv p_{\hat F_n,\sigma_n}$ places one Gaussian spike at each data point, which ensures weak convergence to $P_0$ (since $\hat F_n\to P_0$ weakly $P_0^\infty$-almost surely and the bandwidth vanishes as $n\to\infty$) but may cause Hellinger non-convergence if $\sigma_n$ goes to $0$ so fast that $\hat p_n$ becomes too spiky. The condition $\lim_{n\to\infty}n\sigma_n=\infty$ rules out this possibility, so our requirement that, for large $n$, the posterior does not put mass on faster-decreasing values of $\sigma$ makes intuitive sense as a way of preventing the worst-case KDE oscillations.

Our condition on the marginal posterior of $\sigma$, which is the fundamental one from a conceptual point of view, differs from what traditional prior entropy techniques require, namely an exponentially decaying prior mass for sets of densities with $\sigma<\widetilde \sigma_n$, for some appropriately vanishing positive sequence $(\widetilde \sigma_n)_{n\in\mathbb N}$. This shift from prior to posterior behavior is crucial: for instance, it allows us to dispense with any tail requirements on the marginal prior on $\sigma^{-2}$ when $F$ is modeled via a conditionally conjugate prior (as in Theorem~\ref{thm:mixture_consistency_conjugate}). Instead, when the mixing measure prior is left unrestricted, the reformulation of our posterior requirement on $\sigma$ in terms of the prior condition \eqref{eq:prior_sigma} makes it possible to compare with existing results. In particular, Theorem 7.13 in \cite{ghosal2017fundamentals}, adapted from \cite{ghosal1999posterior}, requires \eqref{eq:prior_sigma} with $r=1$ when $\widebar F$ is compactly supported and with $r=1/2$ when $\widebar F$ has sub-Gaussian tails (under an independent DP prior for $F$), while \cite{lijoi2005consistency} impose \eqref{eq:prior_sigma} with $r=1$ (under an independent prior for $F$ yielding a finite first moment for $\widebar F$). Our requirement $r\in(0,1)$ is more flexible than $r=1/2$ in \cite{ghosal1999posterior} and comes arbitrarily close to $r=1$. Notably, it is satisfied with $r=1/2$ when the marginal prior for $\sigma^{-2}$ is Gamma, which yields Theorem~\ref{thm:mixture_consistency_gamma}.

Finally, we discuss the two additional conditions on $p_0$ (besides its belonging to the KL support of $\Pi$) appearing in Theorems~\ref{thm:mixture_consistency_gamma}, \ref{thm:mixture_consistency_conjugate} and~\ref{thm:consistency_mixtures_general}, as well as in Theorem~\ref{thm:mixture_consistency_truncated} below: that $\int_\mathbb R (\log p_0(x))_{-}P_0(\mathrm dx)<\infty$ and that $\int_\mathbb R \log (1+|x|)P_0(\mathrm dx)<\infty$. Neither condition is strictly implied by $p_0$ lying in the prior KL support, so, from a purely logical perspective, they are genuinely additional requirements. Nevertheless, two remarks are in order. First, both impose extremely weak tail conditions. Focusing on the finite logarithmic moment condition (which in fact implies $\int_\mathbb R (\log p_0(x))_{-}P_0(\mathrm dx)<\infty$; see Lemma~\ref{lem:log_moment} in the Supplement), notice that for every $\eta>0$ there exists $M\in(0,\infty)$ large enough that $|x|>M$ implies $\log(1+|x|)\le |x|^\eta$, and therefore $\int_\mathbb R \log (1+|x|)P_0(\mathrm dx)\le\log(1+M)+\int_\mathbb R |x|^\eta P_0(\mathrm dx)$.
As a consequence, it is enough for $P_0$ to have a finite moment of some (however small) positive order for the condition to hold, which covers very heavy-tailed data-generating distributions.

Second, and perhaps more interestingly, the logarithmic moment condition is implied by the state-of-the-art sufficient conditions for $p_0$ to lie in the KL support of $\Pi$ (when the latter is of product form), as studied by \cite{ghosal1999posterior,tokdar2006posterior,wu2008kullback}. These standard conditions to ascertain KL support are summarized in the following result.

\begin{proposition}[\cite{ghosal2017fundamentals}, Example 7.4]\label{pro:sota_KL_support}
    Assume that
    \begin{enumerate}
        \item $\int_\mathbb R \log p_0(x) P_0(\mathrm dx)<\infty$,
        \item $-\int_\mathbb R \log\!\left(\inf\{p_0(x-y) : y\in\mathbb R,\,|y|<\delta\}\right)\!P_0(\mathrm dx)<\infty$ for some $\delta>0$,
        \item $\int_{\mathbb R}|x|^{2+\eta}P_0(\mathrm dx)<\infty$ for some $\eta>0$.
    \end{enumerate}
    Then $p_0$ is in the KL support of any infinite Gaussian location mixture prior $\Pi(\mathrm dF,\mathrm d\sigma)=\Pi_1(\mathrm dF)\times \Pi_2(\mathrm d\sigma)$ with full support on $\mixspace$.
\end{proposition}

Thus, condition 3 in Proposition~\ref{pro:sota_KL_support} is much stronger than $\int_\mathbb R \log (1+|x|)P_0(\mathrm dx)<\infty$, as it requires a finite moment of order larger than $2$; instead, any positive order suffices for us \citep[][also relies on the weaker $\int_{\mathbb R}|x|^{\eta}P_0(\mathrm dx)<\infty$ for some $\eta>0$, although his analysis is restricted to Dirichlet process priors on $F$]{tokdar2006posterior}. Hence, although technically an additional condition on top of KL support, for all practical purposes this requirement may be seen as part of the KL support assumption for this class of models. These observations allow us to reframe Theorem~\ref{thm:consistency_mixtures_general} as follows when the prior is of product form across $F$ and $\sigma$ (the immediate proof of Theorem~\ref{thm:mixture_consistency_sota} is omitted).

\begin{theorem}\label{thm:mixture_consistency_sota}
    Consider an infinite Gaussian location mixture model with prior $\Pi(\mathrm dF,\mathrm d\sigma)=\Pi_1(\mathrm dF)\times \Pi_2(\mathrm d\sigma)$ and $\underline{\sigma}_n$-concentrating posterior, where $\underline{\sigma}_n\ge cn^{-r}$ for some $c>0$, $r\in(0,1)$ and all large $n\in\mathbb N$. If $p_0$ is in the KL support of $\Pi$ as ensured by Proposition~\ref{pro:sota_KL_support}, then the posterior is Hellinger consistent at $p_0$.
\end{theorem}

\section{Weak consistency}\label{sec:weak_consistency}

Having presented our results for infinite Gaussian location mixtures, we now take a step back and examine the more general theory behind them. We begin by recalling Schwartz's weak consistency result and some of its immediate consequences for Hellinger consistency. For $\varepsilon>0$ and a metric $\mathcal D$ on $\mathcal P$, let $A_\varepsilon:=\{p\in\mathcal P : \mathcal D(p,p_0)<\varepsilon\}$. \cite{barron1988exponential}, as a refinement of \cite{schwartz1965bayes}, showed that if $p_0$ is in the KL support of $\Pi$, then $\lim_{n\to\infty}\Pi(A_\varepsilon^c\mid X_{1:n}) = 0$ holds $P_0^\infty$-almost surely as long as there exist tests $\psi_n:\mathcal X^n \to [0,1]$ and disjoint decompositions $\mathcal P=\mathcal P_{n,1}\cup \mathcal P_{n,2}$ such that $\Pi\big(\mathcal P_{n,2}\big)\le e^{-cn}$, $P_0^\infty\!\left(\lim_{n\to\infty}\psi_n(X_{1:n}) =0\right)=1$ and $\sup_{p\in A_\varepsilon^c\cap \mathcal P_{n,1}}\int_{\mathcal X^n} (1-\psi_n(x_{1:n}))P^n(\mathrm dx_{1:n})\le e^{-cn}$
for some $c>0$ and all large $n\in\mathbb N$. Importantly, if $\mathcal D=d_w$ in the definition of $A_\varepsilon$, a valid sequence of tests $(\psi_n)_{n\in\mathbb N}$ always exists (with $\mathcal P_{n,1}\equiv \mathcal P$), and weak consistency therefore holds at any $p_0$ in the KL support of the prior; see Lemma~\ref{lem:schwartz} in the Supplement. To obtain appropriate tests for $\mathcal D=h$, instead, a popular approach pioneered by \cite{ghosal1999posterior} and \cite{barron1999consistency} is to ensure that
\begin{equation}\label{eq:prior_entropy}
    \log N(\varepsilon,\mathcal P_{n,1},h)\le n\varepsilon^2, \qquad \Pi(\mathcal P_{n,2})\le e^{-cn}
\end{equation}
for some $c>0$, all small $\varepsilon>0$, and all large $n\in\mathbb N$.

The study of conditions like \eqref{eq:prior_entropy}, to be imposed in addition to KL support, is motivated by the fact that, in general, weak consistency is not enough to deduce Hellinger consistency, since $d_w$ induces a weaker topology than $h$; thus, further assumptions may be needed to ensure posterior consistency in the latter metric. Indeed, \cite{barron1999consistency} presented a Bayesian model that, while featuring the uniform distribution on $[0,1]$ in the KL support of the prior, is Hellinger inconsistent at that same density; see also \cite{bariletto2025necessary} for a recent discussion of this example.

Nevertheless, in important cases of interest, weak consistency is a powerful result that suffices to deduce Hellinger consistency. For instance, \cite{bariletto2025identifiability} recently examined parametric models, practically all of which allow weak consistency to be upgraded to Hellinger consistency owing to their inherently limited flexibility. In particular, the authors establish that, for the posterior to be weakly consistent (by Schwartz's theorem) but to fail Hellinger consistency, the model must contain densities that oscillate arbitrarily often, and in a specific way, around $p_0$. More precisely, assuming for instance that $\mathcal X=\mathbb R$ and that $p_0$ and all $p\in\mathcal P$ are continuous, \cite{bariletto2025identifiability} show that Hellinger inconsistency forces the model to contain a sequence of densities $(p_j)_{j\in\mathbb N}$ such that $P_j\to P_0$ weakly as $j\to\infty$ and $\inf_{j\in\mathbb N}h(p_j,p_0)>0$; this, in turn, implies that the number $O_j$ of oscillations of $p_j$ around $p_0$, i.e., the minimum number of disjoint open intervals whose union is $\{x\in\mathbb R : p_j(x)>p_0(x)\}$, satisfies $\lim_{j\to\infty}O_j=\infty$; see \cite{bariletto2026geometry} for a generalization to $\mathcal X=\mathbb R^d$, $d\ge 1$.

Although originally applied to parametric models, these insights turn out to be useful in interesting nonparametric settings as well. For instance, as the next result shows, an infinite Gaussian location mixture model with a marginal prior on $\sigma$ supported on $[\underline{\sigma},\infty)$, for some $\underline{\sigma}>0$, achieves Hellinger consistency at any $p_0$ in the KL support of the prior. This is a straightforward consequence of Schwartz's weak consistency, combined with the impossibility for any sequence $(P_j)_{j\in\mathbb N}$ in the support of the posterior to approximate $P_0$ weakly but not in the Hellinger sense.

\begin{proposition}\label{pro:consistency_sigma_bounded}
    Consider an infinite Gaussian location mixture model with
    $$\Pi(\{(F,\sigma)\in\mixspace:\sigma\ge\underline{\sigma}\})=1$$
    for some $\underline{\sigma}>0$. If $p_0$ is in the KL support of $\Pi$, the posterior is Hellinger consistent at $p_0$.
\end{proposition}

The idea behind the proof of Proposition~\ref{pro:consistency_sigma_bounded} is simple: if the prior does not support values of $\sigma$ approaching $0$, then weak convergence of Gaussian location mixtures in the model implies Hellinger convergence of their densities, so the two corresponding notions of posterior consistency coincide. In other words, within the support of such a prior, infinite Gaussian mixtures cannot weakly approximate a distribution without also approximating its density in Hellinger distance, because the kind of pathological oscillatory behavior studied by \cite{bariletto2025identifiability} is incompatible with a scale parameter that stays bounded away from $0$. Therefore, Schwartz's weak consistency result readily translates into Hellinger consistency under mere KL support, even in this infinite-dimensional setting.

As with the results of Section~\ref{sec:mixtures}, Proposition~\ref{pro:consistency_sigma_bounded} imposes no restriction on the joint prior for $(F,\sigma)$ or on $\widebar F$: when $\Pi(\{(F,\sigma)\in\mixspace : \sigma\ge\underline{\sigma}\})=1$, no entropy calculations are needed, and Hellinger consistency follows immediately from Schwartz's weak consistency. Not surprisingly, the more common and delicate scenario where the prior supports arbitrarily small values of $\sigma$, which is covered by the results of Section~\ref{sec:mixtures}, is naturally handled by considering growing sets of mixtures with $\sigma\ge\underline{\sigma}_n$ and $\lim_{n\to\infty}\underline{\sigma}_n=0$, as we show next.

\section{Bayesian sieves}\label{sec:bayesian_sieve}

In the previous section, we discussed how, given Schwartz's weak consistency result, oscillatory densities that weakly approximate the true distribution and receive posterior support are the only obstacle preventing KL support from yielding Hellinger posterior consistency. This is clearly illustrated by the only known example of Hellinger inconsistency under KL support, due to \cite{barron1999consistency}: there, the posterior puts persistently high mass on sets of discontinuous and oscillatory densities that converge weakly to the true density by closely approximating any random realization of the empirical distribution $\hat F_n$; see \cite{bariletto2025necessary} for a discussion of this and other pathological aspects of the example.

Hence, a natural strategy to upgrade Schwartz's analysis to Hellinger consistency is to investigate whether the posterior concentrates on sets of densities that do not exhibit the behavior required for Hellinger inconsistency. To this end, we introduce the following key concept.

\begin{definition}\label{def:bayesian_sieve}
    A sequence of sets $(\mathcal P_n)_{n\in\mathbb N}$, with $\mathcal P_n\subseteq \mathcal P$ for all $n\in\mathbb N$, is a \emph{Bayesian sieve under $P_0$} if there exists an event of $P_0^\infty$-probability one on which
    \begin{align*}
        \limsup_{n\to\infty}\sup_{p\in\mathcal P_n}\frac{1}{n}\log  R_n(p)\leq 0\qquad \text{and} \qquad
        \lim_{n\to\infty}\Pi(\mathcal P_n\mid X_{1:n})=1.
    \end{align*}
\end{definition}

In other words, a Bayesian sieve $(\mathcal P_n)_{n\in\mathbb N}$ is such that, $P_0^\infty$-almost surely and for any $\beta>0$, the bound $\sup_{p\in\mathcal P_n}R_n(p) \le e^{\beta n}$ holds for all large $n\in\mathbb N$; that is, the largest likelihood ratio among the members of $\mathcal P_n$ does not grow exponentially in $n$ \citep{van1993hellinger,walker2001,van2009empirical}. This is directly related to our previous discussion of oscillatory behavior supported by the posterior: an exponential growth of $\sup_{p\in\mathcal P_n}R_n(p)$ would be necessarily tied to the existence of some sequence $p_n\in\mathcal P_n$ that (a) tracks the empirical distribution and (b) oscillates with increasing frequency (because tracking would need to happen for a non-negligible set of realizations of the data sequence), thus achieving an exponentially large likelihood ratio and converging weakly to $P_0$. The first condition in Definition~\ref{def:bayesian_sieve} rules out precisely this type of pathological behavior along $(\mathcal P_n)_{n\in\mathbb N}$. Instead, what makes this sequence a \emph{Bayesian} sieve is that $\lim_{n\to\infty} \Pi(\mathcal P_n\mid X_{1:n})=1$. In other words, $(\mathcal P_n)_{n\in\mathbb N}$ is a sequence of sets of densities on which the posterior distribution concentrates, i.e., these sets are ``automatically selected'' by the Bayesian inference procedure under study as $n$ grows.

As anticipated, the existence of a Bayesian sieve has the following important implication for Hellinger consistency.

\begin{theorem}\label{thm:abstract_bayesian_sieve}
    Assume that $p_0$ lies in the KL support of $\Pi$ and that a Bayesian sieve under $P_0$ exists. Then the posterior distribution is Hellinger consistent at $p_0$.
\end{theorem}

That is, $p_0$ lying in the prior KL support and admitting a Bayesian sieve is enough to conclude Hellinger posterior consistency. The proof of Theorem~\ref{thm:abstract_bayesian_sieve} works by analyzing the denominator and numerator of $\Pi(\{p\in\mathcal P : h(p,p_0)\ge \varepsilon\}\mid X_{1:n})$ separately (recall Equation~\eqref{eq:posterior}): the former decays to $0$ more slowly than any exponential in $n$ thanks to KL support, while the latter may be in turn additively decomposed by intersecting $\{p\in\mathcal P : h(p,p_0)\ge \varepsilon\}$ with $\mathcal P_n$ and its complement; the first set lies inside the Bayesian sieve, so on it the likelihood ratios are well behaved and exponential convergence to $0$ is deduced, while the second set lies outside the Bayesian sieve and therefore receives asymptotically vanishing posterior mass.

On a conceptual level, the Bayesian sieve approach to Hellinger consistency bears interesting connections with fractional posteriors \citep{walker2001}. For $\alpha\in(0,1)$, define the $\alpha$-posterior distribution as
\begin{equation*}
    \Pi_\alpha(\mathcal S\mid X_{1:n}):=\frac{\int_{\mathcal S}\prod_{i=1}^n p^\alpha(X_i)\,\Pi(\mathrm dp)}{\int_{\mathcal P}\prod_{i=1}^n p^\alpha(X_i)\,\Pi(\mathrm dp)}.
\end{equation*}
That is, $\Pi_\alpha(\cdot\mid X_{1:n})$ differs from the standard posterior distribution in that the product likelihood is raised to a fractional power. Interestingly, the $\alpha$-posterior is Hellinger consistent at any $p_0$ in the KL support of $\Pi$, for any $\alpha\in(0,1)$, without the need for any additional condition. One way to read this result, which relates to our reasoning on Bayesian sieves with traditional posteriors, is that the $\alpha$-posterior may be rewritten as
\begin{equation*}
    \Pi_\alpha(\mathcal S\mid X_{1:n})=\frac{\int_{\mathcal S}\prod_{i=1}^n p(X_i)\,\Pi_{n,\alpha}(\mathrm dp)}{\int_{\mathcal P}\prod_{i=1}^n p(X_i)\,\Pi_{n,\alpha}(\mathrm dp)}, \qquad \Pi_{n,\alpha}(\mathrm dp):= \frac{\Pi(\mathrm dp)}{\prod_{i=1}^n p^{1-\alpha}(X_i)},
\end{equation*}
where $\Pi_{n,\alpha}$ is a data-dependent modification of the original prior $\Pi$. In other words, the $\alpha$-posterior coincides with a traditional posterior obtained using a prior that down-weights densities achieving a high product likelihood. The automatic Hellinger consistency of $\alpha$-posteriors, then, can be interpreted as an outcome enforced through the prior, which discounts precisely those densities that cause problematic data-tracking behavior. With Bayesian sieves, instead, we leave the prior unchanged but verify that the posterior distribution does not place persistent mass on such oscillatory density sets.

It is also worth highlighting some important connections with the existing literature. As mentioned, the predominant approach to Hellinger consistency in nonparametric problems consists in decomposing $\mathcal P$ into two disjoint sets $\mathcal P_{n,1}$ and $\mathcal P_{n,2}$, the former of slowly growing complexity and the latter receiving exponentially small prior mass; recall Equation~\eqref{eq:prior_entropy}. Although this may be reminiscent of our strategy, in that $\mathcal P_n$ may be associated with $\mathcal P_{n,1}$ as a set on which regular behavior holds, the approaches are conceptually quite different. While the prior entropy route ensures Hellinger consistency by requiring prior concentration on low-complexity densities, we leverage a sieve (i) that is naturally selected by the posterior and (ii) where data tracking, which prevents Hellinger convergence from following from weak convergence, is ruled out.

A deeper connection between the two perspectives emerges, however, when looking directly at the testing approach outlined in Section~\ref{sec:weak_consistency}. As shown, for instance, in Proposition~6.22 of \cite{ghosal2017fundamentals} \citep[see also][]{barron1988exponential}, if $p_0$ lies in the KL support of $\Pi$, then a sequence of sets $\mathcal Q_n\subseteq\mathcal P$ satisfies $\Pi(\mathcal Q_n\mid X_{1:n})\le e^{-Cn}$ for some $C>0$ and all large $n$, $P_0^\infty$-almost surely, if and only if each $\mathcal Q_n$ can be partitioned as $\mathcal Q_n=\mathcal Q_{n,1}\cup\mathcal Q_{n,2}$ in such a way that (i) $\Pi(\mathcal Q_{n,2})\le e^{-C_1n}$ for all large $n$, and (ii) there exist tests $\psi_n:\mathcal X^n\to[0,1]$ with $\sup_{p\in\mathcal Q_{n,1}}\int_{\mathcal X^n}(1-\psi_n(x_{1:n}))P^n(\mathrm dx_{1:n})\le e^{-C_2n}$ and $\psi_n\to0$ $P_0^\infty$-almost surely,
for some $C_1,C_2>0$. In other words, exponentially fast posterior decay is equivalent to the existence of a testing scheme of the Schwartz type.

In our setting, let $A_\varepsilon:=\{p\in\mathcal P:h(p,p_0)<\varepsilon\}$ and $\mathcal Q_n:=A_\varepsilon^c\cap\mathcal P_n$, where $(\mathcal P_n)_{n\in\mathbb N}$ is a Bayesian sieve. The proof of Theorem~\ref{thm:abstract_bayesian_sieve} shows that $\Pi(\mathcal Q_n\mid X_{1:n})\le e^{-n\varepsilon^2/16}$ for all large $n$, $P_0^\infty$-almost surely, so a suitable testing scheme must exist for $\mathcal Q_n$. In fact, this scheme can be made explicit: take $\mathcal Q_{n,1}:=\mathcal Q_n$, $\mathcal Q_{n,2}:=\emptyset$ and, for some $\beta\in(0,\varepsilon^2)$, define the generalized likelihood ratio tests $\psi_n:=1_{(e^{\beta n},\infty)}\big(\sup_{q\in\mathcal P_n}R_n(q)\big)$, where $1_A$ denotes the indicator function of a set $A$. Then $\psi_n=0$ for all large $n$ $P_0^\infty$-almost surely, by the definition of a Bayesian sieve. At the same time, for every $p\in\mathcal Q_n$, an application of Markov's inequality gives
$$\int_{\mathcal X^n}(1-\psi_n(x_{1:n}))P^n(\mathrm dx_{1:n})\le e^{\beta n/2}\left(1-\frac{h^2(p,p_0)}{2}\right)^n\le e^{-n(\varepsilon^2-\beta)/2}.$$

In other words, our Bayesian sieve approach may be reinterpreted as follows: first, it identifies a sequence of sets $(\mathcal P_n)_{n\in\mathbb N}$ on which (i) the posterior concentrates, so that $\mathcal P_n^c$ may be ignored for consistency purposes, and (ii) the generalized likelihood ratio tests $\psi_n$ of $p_0$ against Hellinger alternatives vanish $P_0^\infty$-almost surely under the null and have exponentially small type II error; then, it leverages the sequence $(\psi_n)_{n\in\mathbb N}$ to obtain exponentially fast posterior decay on $A_\varepsilon^c\cap\mathcal P_n$ via Schwartz's testing argument. This departs from the prior entropy approach of Equation~\eqref{eq:prior_entropy}, in that exponentially decaying prior mass outside low-complexity regions is replaced by posterior concentration on sets that admit appropriate Schwartz-type tests. As the results of Section~\ref{sec:mixtures} illustrate, this change in perspective can lead to sharper results: the assumptions on the prior needed to obtain the metric entropy conditions in Equation~\eqref{eq:prior_entropy} may turn out to be unnecessarily strict, compared to simply observing that a Bayesian sieve naturally exists and automatically ensures consistency.

\subsection{A Bayesian sieve for infinite Gaussian mixtures}\label{sec:sieve_mixtures}

We conclude this section by showing how the results of Section~\ref{sec:mixtures} about mixtures fit into the abstract framework just developed. Recall the notion of a $\underline{\sigma}_n$-concentrating posterior introduced in Definition~\ref{def:post_sigma}. As the next theorem shows, such a posterior, for a suitable choice of the sequence $(\underline{\sigma}_n)_{n\in\mathbb N}$, yields a Bayesian sieve and therefore Hellinger consistency.

\begin{theorem}\label{thm:mixture_consistency_truncated}
    Consider an infinite Gaussian location mixture model, with $p_0$ in the KL support of the prior and $\int_\mathbb R (\log p_0(x))_{-}P_0(\mathrm dx)<\infty$.
    Suppose that the posterior is $\underline{\sigma}_n$-concentrating for some $(\underline{\sigma}_n)_{n\in\mathbb N}\in(0,1)^\mathbb N$, and that there exists a positive sequence $(K_n)_{n\in\mathbb N}$ satisfying $\lim_{n\to\infty}K_n=\infty$ and
    \begin{align}
        &\lim_{n\to\infty}P_0(\{x\in\mathbb R : |x|>K_n\})\log(1/\underline{\sigma}_n)=0, \label{eq:Kn_tail}\\
        &\lim_{n\to\infty}\frac{\left[K_n+\log^{1/2}(K_n/\underline{\sigma}_n)\right]\log^2(K_n/\underline{\sigma}_n)}{n\underline{\sigma}_n}=0. \label{eq:Kn_entropy}
    \end{align}
    Then there exists $\overline{\sigma}>1$ such that $(\mathcal P_n)_{n\in\mathbb N}$, with
    $\mathcal P_n:=\{p_{F,\sigma} : F\in\mathscr P(\mathbb R), \,\sigma\in[\underline{\sigma}_n, \overline{\sigma}]\}$,
    is a Bayesian sieve under $P_0$. Hence, by Theorem~\ref{thm:abstract_bayesian_sieve}, the posterior is Hellinger consistent at $p_0$.
\end{theorem}

The proof of Theorem~\ref{thm:mixture_consistency_truncated} relies on the fact that, when $(\underline{\sigma}_n)_{n\in\mathbb N}$ and $(K_n)_{n\in\mathbb N}$  satisfy conditions \eqref{eq:Kn_tail} and \eqref{eq:Kn_entropy}, the likelihood ratio is well behaved on a set of increasing posterior mass, which we exploit as a Bayesian sieve. The proof (see Lemma~\ref{lem:single_scale} in the Supplement) reveals that this control of the likelihood ratio is achieved through bracketing entropy calculations, but the goal of such calculations should not be confused with that of the standard prior entropy approach surveyed above (recall Equation~\eqref{eq:prior_entropy}). In the latter, one constrains the entropy of sets of high prior mass in order to directly construct Schwartz's sequence of tests; in our approach, we first verify posterior concentration on a certain set of densities, and then use entropy estimates to check that, on that set, the likelihood ratio is well behaved and oscillatory data tracking is ruled out.

\section{Discussion}\label{sec:discussion}

We have proposed to study Hellinger posterior consistency from the perspective of Bayesian sieves, that is, sequences of sets of densities on which the posterior concentrates and over which the likelihood ratio is suitably controlled. Rather than seeking entropy-based conditions on sets of high prior mass, our approach takes weak consistency under KL support as given and isolates what must go wrong for Hellinger consistency to fail: persistent posterior support for oscillatory densities that track the empirical distribution and thus achieve exponentially large likelihood ratios. Our main abstract result shows that ruling out such behavior on a set selected by the posterior itself is enough to upgrade weak consistency to Hellinger consistency. In the context of infinite Gaussian location mixtures, this change of perspective has concrete consequences. The relevant Bayesian sieve consists of mixtures whose bandwidth does not vanish faster than $n^{-r}$ for some $r\in(0,1)$, in line with classical Hellinger consistency conditions for the Gaussian KDE, and the posterior naturally concentrates on these densities under two popular modeling choices: a conjugate prior on the precision parameter, and a conditionally conjugate prior on the mixing measure. In the first case, the likelihood ratio is controlled uniformly over all mixing measures in the sieve, so that the prior on the mixing measure plays no role beyond KL support; this allows us to dispense with the conditions usually imposed on the prior centering measure and with prior independence. In the second case, the conditionally conjugate structure prevents the posterior from favoring small scale parameters, allowing us to dispense with tail conditions on the prior for the precision parameter.

We envision applications of the Bayesian sieve view of posterior consistency well beyond univariate infinite Gaussian location mixtures. Two natural extensions, for which we foresee no fundamental obstacle beyond more involved calculations, are to (a) location-scale and (b) multivariate Gaussian mixtures. Moreover, the control of likelihood ratios that underlies the definition of a Bayesian sieve has been analyzed before in the context of sieve and maximum likelihood estimators, and general techniques to achieve it are available \citep{van1993hellinger}; further extensions to non-Gaussian kernels, or to models other than infinite mixtures, therefore appear to be technically possible. More broadly, we regard the Bayesian sieve approach, and the quite general consistency conditions for infinite Gaussian location mixtures to which it leads, as a manifestation of the remarkable robustness of Bayesian density estimation procedures from the standpoint of asymptotic consistency. We believe that this robustness deserves further investigation, both in the setting considered here and in more general ones, for instance under richer data dependence structures or various forms of model misspecification.

\appendix
\renewcommand{\thesection}{S\arabic{section}}
\renewcommand{\theHsection}{S\arabic{section}}
\setcounter{section}{0}

\clearpage
\section*{Supplement}
\addcontentsline{toc}{section}{Supplement}

This supplement contains the proofs of all results stated in the paper. Section~\ref{sec:S_notation} introduces some additional notation. Section~\ref{sec:S_general} collects general results on posterior distributions and contains the proof of Theorem~\ref{thm:abstract_bayesian_sieve}. Section~\ref{sec:S_mixtures} is devoted to infinite Gaussian location mixture models and contains the proofs of Proposition~\ref{pro:consistency_sigma_bounded} and Theorems~\ref{thm:mixture_consistency_gamma}, \ref{thm:mixture_consistency_conjugate}, \ref{thm:consistency_mixtures_general} and~\ref{thm:mixture_consistency_truncated} (the proof of Theorem~\ref{thm:mixture_consistency_sota} is immediate and omitted, as noted in Section~\ref{sec:mixtures}). Lemmas, sections and equations whose number carries the prefix ``S'' refer to this supplement.

\section{Additional notation}\label{sec:S_notation}

Besides the notation of Section~\ref{sec:notation}, the proofs use the following. $\mathbb E_{P_0}$ and $\mathbb E_{P_0^n}$ denote expectation with respect to $P_0$ and $P_0^n$. For $y\in\mathbb R$, $y_+:=\max\{y,0\}$, and $\lceil y\rceil$ is the smallest integer not smaller than $y$. For a measure $\nu$ on $\mathcal X$ and $q\in[1,\infty]$, $L_q(\nu)$ denotes the usual space of $q$-integrable functions with norm $\|\cdot\|_{L_q(\nu)}$. Recall that, for any two densities $p_1$ and $p_2$, $\int_{\mathcal X}\sqrt{p_1(x)p_2(x)}\,\mu(\mathrm dx)=1-h^2(p_1,p_2)/2$ and $h^2(p_1,p_2)\le\|p_1-p_2\|_{L_1(\mu)}$. For a set $\mathcal S$ of functions in $L_q(\nu)$ and $\delta>0$, $N_{[\,]}(\delta,\mathcal S,L_q(\nu))$ denotes the $L_q(\nu)$-bracketing number of $\mathcal S$ at scale $\delta$, i.e., the minimum number $N$ of pairs $(\ell_j,u_j)$ of functions in $L_q(\nu)$ with $\|u_j-\ell_j\|_{L_q(\nu)}\le\delta$ for $j=1,\ldots,N$, such that every $f\in\mathcal S$ satisfies $\ell_j\le f\le u_j$ $\nu$-almost everywhere for at least one $j$, and $H_{[\,]}(\delta,\mathcal S,L_q(\nu)):=\log N_{[\,]}(\delta,\mathcal S,L_q(\nu))$ denotes the corresponding bracketing entropy.

When $d=1$, we let $\tau(x):=P_0(\{y\in\mathbb R:|y|>x\})$, $x\ge 0$, denote the tail function of $P_0$. For Gaussian mixtures, note that $\sup_{x\in\mathbb R}p_{F,\sigma}(x)\le(2\pi)^{-1/2}\sigma^{-1}$ for all $F\in\mathscr P(\mathbb R)$ and $\sigma>0$. For $M>0$, let $\mathcal F(M)\subseteq \mathscr P(\mathbb R)$ denote the set of probability measures supported in $[-M,M]$ and, for $0<s<S<\infty$, let $\mathcal P_{M,s,S}:=\{p_{F,\sigma}:F\in\mathcal F(M),\ \sigma\in[s,S]\}$; when $M=\infty$, $s=0$ or $S=\infty$, the definition is adapted in the natural way by letting $F$ range over $\mathscr P(\mathbb R)$ and by excluding the limit points $0$ and $\infty$ from the range of $\sigma$ (so that, e.g., $\mathcal P_{\infty,\underline{\sigma},\infty}=\{p_{F,\sigma}:F\in\mathscr P(\mathbb R),\,\sigma\ge\underline{\sigma}\}$).

\section{General results on posterior distributions}\label{sec:S_general}

We first collect general results on posterior distributions that are used repeatedly.

\begin{lemma}[\cite{schwartz1965bayes}]\label{lem:schwartz}
    If $p_0$ is in the KL support of $\Pi$, then, for every weak neighborhood $U$ of $P_0$, $\lim_{n\to\infty}\Pi(\{p\in\mathcal P:P\in U^c\}\mid X_{1:n})=0$ $P_0^\infty$-almost surely.
\end{lemma}

\begin{lemma}\label{lem:denominator}
    Assume that $p_0$ is in the KL support of $\Pi$. Then there exists an event of $P_0^\infty$-probability one on which $0<\int_{\mathcal P}R_n(p)\,\Pi(\mathrm dp)<\infty$ for all $n\in\mathbb N$ and, for every $\eta>0$, $\int_{\mathcal P}R_n(p)\,\Pi(\mathrm dp)\ge e^{-\eta n}$ for all large $n\in\mathbb N$.
\end{lemma}

\begin{proof}
    Throughout, we work on the event that $p_0(X_i)>0$ for all $i\in\mathbb N$, which has $P_0^\infty$-probability one. For every $p\in\mathcal P$,
    \begin{equation}\label{eq:lr_mean}
        \mathbb E_{P_0}\!\left[\frac{p(X_1)}{p_0(X_1)}\right]=\int_{\mathcal X}p(x)1_{\{y\in\mathcal X:p_0(y)>0\}}(x)\,\mu(\mathrm dx)\le 1,
    \end{equation}
    so, by independence and the Fubini--Tonelli theorem,
    \begin{equation*}
        \mathbb E_{P_0^n}\!\left[\int_{\mathcal P}R_n(p)\,\Pi(\mathrm dp)\right]=\int_{\mathcal P}\mathbb E_{P_0^n}[R_n(p)]\,\Pi(\mathrm dp)\le 1.
    \end{equation*}
    Hence $\int_{\mathcal P}R_n(p)\,\Pi(\mathrm dp)<\infty$ $P_0^\infty$-almost surely for each $n$, and therefore for all $n$ simultaneously.

    Now fix $\eta>0$. By assumption, $\Pi(B_{\eta/2})>0$, so we may define the probability measure $\Pi_\eta(\cdot):=\Pi(\,\cdot\cap B_{\eta/2})/\Pi(B_{\eta/2})$. For every $p\in\mathcal P$, write $\ell_p(x):=\log(p(x)/p_0(x))$ for $x$ with $p_0(x)>0$. Since $(\log y)_+\le y$ for all $y>0$, \eqref{eq:lr_mean} gives $\mathbb E_{P_0}[(\ell_p(X_1))_+]\le 1$. Moreover, $\mathrm{KL}(p_0,p)=\mathbb E_{P_0}[(\ell_p(X_1))_-]-\mathbb E_{P_0}[(\ell_p(X_1))_+]$, so that
    \begin{align*}
        \mathbb E_{P_0}[|\ell_p(X_1)|]&=\mathrm{KL}(p_0,p)+2\,\mathbb E_{P_0}[(\ell_p(X_1))_+]\\
        &\le\mathrm{KL}(p_0,p)+2.
    \end{align*}
    Since $\mathrm{KL}(p_0,p)<\eta/2$ for $p\in B_{\eta/2}$, the Fubini--Tonelli theorem yields
    \begin{equation*}
        \mathbb E_{P_0}\!\left[\int_{\mathcal P}|\ell_p(X_1)|\,\Pi_\eta(\mathrm dp)\right]\le\frac{\eta}{2}+2<\infty.
    \end{equation*}
    Hence the set
    \begin{equation*}
        G:=\left\{x\in\mathcal X:p_0(x)>0,\ \int_{\mathcal P}|\ell_p(x)|\,\Pi_\eta(\mathrm dp)<\infty\right\}
    \end{equation*}
    satisfies $P_0(G)=1$, and the function $g(x):=\int_{\mathcal P}\ell_p(x)\,\Pi_\eta(\mathrm dp)$, $x\in G$, is $P_0$-integrable with $\mathbb E_{P_0}[g(X_1)]=-\int_{\mathcal P}\mathrm{KL}(p_0,p)\,\Pi_\eta(\mathrm dp)\ge-\eta/2$. On the event that $X_i\in G$ for all $i\in\mathbb N$, which has $P_0^\infty$-probability one, the function $p\mapsto\sum_{i=1}^n\ell_p(X_i)$ is $\Pi_\eta$-integrable for every $n$, and Jensen's inequality applied to the convex function $y\mapsto e^y$ gives
    \begin{align*}
        \int_{\mathcal P}R_n(p)\,\Pi(\mathrm dp) & \ge\int_{B_{\eta/2}}R_n(p)\,\Pi(\mathrm dp)\\
        &=\Pi(B_{\eta/2})\int_{\mathcal P}\exp\!\left(\sum_{i=1}^n\ell_p(X_i)\right)\Pi_\eta(\mathrm dp)\\
        & \ge\Pi(B_{\eta/2})\exp\!\left(\sum_{i=1}^ng(X_i)\right)>0.
    \end{align*}
    In particular, the denominator is positive for all $n$. Moreover, by the strong law of large numbers, $n^{-1}\sum_{i=1}^ng(X_i)\to\mathbb E_{P_0}[g(X_1)]\ge-\eta/2$ $P_0^\infty$-almost surely, so that
    \begin{align*}
        \liminf_{n\to\infty}\frac1n\log\int_{\mathcal P}R_n(p)\,\Pi(\mathrm dp)&\ge\lim_{n\to\infty}\frac{\log\Pi(B_{\eta/2})}{n}+\lim_{n\to\infty}\frac1n\sum_{i=1}^ng(X_i)\\
        &\ge-\frac{\eta}{2}
    \end{align*}
    $P_0^\infty$-almost surely. Hence $\int_{\mathcal P}R_n(p)\,\Pi(\mathrm dp)\ge e^{-\eta n}$ for all large $n$, $P_0^\infty$-almost surely. Intersecting the corresponding probability-one events over $\eta\in\{1/k:k\in\mathbb N\}$, and noting that the bound for $\eta=1/k$ implies the bound for every $\eta\ge1/k$, completes the proof.
\end{proof}

\begin{lemma}\label{lem:hellinger_numerator}
    For $\varepsilon>0$, let $A_\varepsilon:=\{p\in\mathcal P:h(p,p_0)<\varepsilon\}$. Then $\int_{A_\varepsilon^c}R_n^{1/2}(p)\,\Pi(\mathrm dp)<e^{-n\varepsilon^2/4}$ for all large $n\in\mathbb N$, $P_0^\infty$-almost surely.
\end{lemma}

\begin{proof}
    By independence, for every $p\in\mathcal P$,
    \begin{align*}
        \mathbb E_{P_0^n}\big[R_n^{1/2}(p)\big]&=\left(\int_{\mathcal X}\left(\frac{p(x)}{p_0(x)}\right)^{1/2}p_0(x)1_{\{y\in\mathcal X:p_0(y)>0\}}(x)\,\mu(\mathrm dx)\right)^n\\
        &=\left(\int_{\mathcal X}\sqrt{p(x)p_0(x)}\,\mu(\mathrm dx)\right)^n=\left(1-\frac{h^2(p,p_0)}{2}\right)^n.
    \end{align*}
    By the Fubini--Tonelli theorem and the inequality $1-y\le e^{-y}$,
    \begin{align*}
        \mathbb E_{P_0^n}\!\left[\int_{A_\varepsilon^c}R_n^{1/2}(p)\,\Pi(\mathrm dp)\right]&=\int_{A_\varepsilon^c}\left(1-\frac{h^2(p,p_0)}{2}\right)^n\Pi(\mathrm dp)\\
        &\le\left(1-\frac{\varepsilon^2}{2}\right)^n\le e^{-n\varepsilon^2/2}.
    \end{align*}
    Markov's inequality then gives
    \begin{equation*}
        P_0^n\!\left(\int_{A_\varepsilon^c}R_n^{1/2}(p)\,\Pi(\mathrm dp)\ge e^{-n\varepsilon^2/4}\right)\le e^{-n\varepsilon^2/4},
    \end{equation*}
    which is summable in $n$. The conclusion follows from the first Borel--Cantelli lemma.
\end{proof}

\begin{lemma}\label{lem:prior_mass}
    Assume that $p_0$ is in the KL support of $\Pi$, and let $(\mathcal C_n)_{n\in\mathbb N}$ be subsets of $\mathcal P$ such that $\Pi(\mathcal C_n)\le c_2e^{-c_3n}$ for some $c_2,c_3>0$ and all large $n\in\mathbb N$. Then $\lim_{n\to\infty}\Pi(\mathcal C_n\mid X_{1:n})=0$ $P_0^\infty$-almost surely.
\end{lemma}

\begin{proof}
    By \eqref{eq:lr_mean}, independence and the Fubini--Tonelli theorem, $\mathbb E_{P_0^n}[\int_{\mathcal C_n}R_n(p)\,\Pi(\mathrm dp)]\le\Pi(\mathcal C_n)\le c_2e^{-c_3n}$ for all large $n$. By Markov's inequality,
    \begin{equation*}
        P_0^n\!\left(\int_{\mathcal C_n}R_n(p)\,\Pi(\mathrm dp)\ge e^{-c_3n/2}\right)\le c_2e^{-c_3n/2}
    \end{equation*}
    for all large $n$, which is summable in $n$, so, by the first Borel--Cantelli lemma, $\int_{\mathcal C_n}R_n(p)\,\Pi(\mathrm dp)<e^{-c_3n/2}$ for all large $n$, $P_0^\infty$-almost surely. Combining this with Lemma~\ref{lem:denominator} applied with $\eta=c_3/4$, we obtain $\Pi(\mathcal C_n\mid X_{1:n})\le e^{-c_3n/4}$ for all large $n$, $P_0^\infty$-almost surely.
\end{proof}

\begin{proof}[Proof of Theorem~\ref{thm:abstract_bayesian_sieve}]
    Fix $\varepsilon>0$, let $A_\varepsilon:=\{p\in\mathcal P : h(p,p_0)<\varepsilon\}$, and let $(\mathcal P_n)_{n\in\mathbb N}$ be a Bayesian sieve under $P_0$ (Definition~\ref{def:bayesian_sieve}). By Lemmas~\ref{lem:denominator} and~\ref{lem:hellinger_numerator} and by the definition of a Bayesian sieve, there exists an event of $P_0^\infty$-probability one on which the following hold:
    \begin{enumerate}
        \item[(a)] $p_0(X_i)>0$ for all $i\in\mathbb N$ and $0<\int_{\mathcal P}R_n(p)\,\Pi(\mathrm dp)<\infty$ for all $n\in\mathbb N$;
        \item[(b)] for every $\delta>0$, $\int_{\mathcal P}R_n(p)\,\Pi(\mathrm dp)\ge e^{-\delta n}$ for all large $n$;
        \item[(c)] $\int_{A_\varepsilon^c}R_n^{1/2}(p)\,\Pi(\mathrm dp)\le e^{-n\varepsilon^2/4}$ for all large $n$;
        \item[(d)] $\lim_{n\to\infty}\Pi(\mathcal P_n\mid X_{1:n})=1$;
        \item[(e)] for every $\beta>0$, $\sup_{p\in\mathcal P_n}R_n(p)\le e^{\beta n}$ for all large $n$.
    \end{enumerate}
    
    We fix a realization $X_{1:\infty}$ in this event for the rest of the proof. Since $A_\varepsilon^c\subseteq(A_\varepsilon^c\cap\mathcal P_n)\cup\mathcal P_n^c$,
    \begin{equation*}
        \Pi(A_\varepsilon^c\mid X_{1:n})\le \Pi(A_\varepsilon^c\cap \mathcal P_n\mid X_{1:n}) + \Pi(\mathcal P_n^c\mid X_{1:n}),
    \end{equation*}
    and the second term on the right-hand side tends to zero by (d). We are thus left to bound the first term. By (a) and (b), for every $\delta>0$ and all large $n$,
    \begin{align*}
        \Pi(A_\varepsilon^c\cap \mathcal P_n\mid X_{1:n})&=\frac{\int_{A_\varepsilon^c\cap \mathcal P_n}R_n(p)\,\Pi(\mathrm dp)}{\int_{\mathcal P}R_n(p)\,\Pi(\mathrm dp)}\\
        &\le e^{\delta n}\int_{A_\varepsilon^c\cap \mathcal P_n} R_n(p)\,\Pi(\mathrm dp).
    \end{align*}
     For every $p\in\mathcal P_n$, we have $R_n(p)=R_n^{1/2}(p)\,R_n^{1/2}(p)\le(\sup_{q\in\mathcal P_n}R_n(q))^{1/2}R_n^{1/2}(p)$. Integrating over $A_\varepsilon^c\cap\mathcal P_n$ and using (e), for every $\beta>0$ and all large $n$,
    \begin{align*}
        \int_{A_\varepsilon^c\cap \mathcal P_n} R_n(p)\,\Pi(\mathrm dp) &\le \left(\sup_{q\in\mathcal P_n} R_n(q)\right)^{1/2} \int_{A_\varepsilon^c} R_n^{1/2}(p)\,\Pi(\mathrm dp)\\
        &\le e^{\beta n/2}\int_{A_\varepsilon^c} R_n^{1/2}(p)\,\Pi(\mathrm dp).
    \end{align*}
    Combining all of the above with (c), for every $\delta,\beta>0$ and all large $n$, we obtain
    \begin{equation*}
        \Pi(A_\varepsilon^c\cap \mathcal P_n\mid X_{1:n}) \le \exp\!\left[-n\left(\frac{\varepsilon^2}{4} - \delta - \frac{\beta}{2}\right)\right].
    \end{equation*}
    Choosing $\delta=\beta=\varepsilon^2/8$, the right-hand side equals $e^{-n\varepsilon^2/16}$, which tends to zero. Since the realization was arbitrary within an event of $P_0^\infty$-probability one, and $\varepsilon>0$ was arbitrary, the posterior is Hellinger consistent at $p_0$.
\end{proof}

\section{Infinite Gaussian location mixture models}\label{sec:S_mixtures}

We now turn to infinite Gaussian location mixture models, starting with the case of a scale parameter bounded away from zero under the prior.

\begin{proof}[Proof of Proposition~\ref{pro:consistency_sigma_bounded}]
    Consider a sequence $(p_{F_j,\sigma_j})_{j\in\mathbb N}$ of densities in $\mathcal P_{\infty,\underline{\sigma},\infty}$, and assume that $\lim_{j\to\infty} d_w(P_{F_j,\sigma_j}, P_0)=0$.
    
    We first show that $\lim_{j\to\infty}h(p_{F_j,\sigma_j},p_0)=0$. Since $(P_{F_j,\sigma_j})_{j\in\mathbb N}$ converges weakly, it is tight. Therefore, $(\sigma_j)_{j\in\mathbb N}$ is bounded: otherwise, since $p_{F_j,\sigma_j}(x)\le(2\pi)^{-1/2}\sigma_j^{-1}$ for all $x\in\mathbb R$, along a subsequence with $\sigma_j\to\infty$ we would have $P_{F_j,\sigma_j}([-K,K])\le 2K(2\pi)^{-1/2}\sigma_j^{-1}\to0$ for every $K>0$, contradicting tightness. Let $S:=\sup_{j\in\mathbb N}\sigma_j<\infty$ and write $P_{F_j,\sigma_j}$ as the law of $Z_j+\sigma_j\xi$, where $Z_j\sim F_j$ and $\xi\sim N(0,1)$ are independent. Then, for every $K>0$,
    \begin{equation*}
        F_j(\{z\in\mathbb R:|z|>2K\})\le P_{F_j,\sigma_j}(\{x\in\mathbb R:|x|>K\})+\mathbb P(S|\xi|>K),
    \end{equation*}
    so $(F_j)_{j\in\mathbb N}$ is tight as well. Take any subsequence. By Prokhorov's theorem and the boundedness of $(\sigma_j)_{j\in\mathbb N}$, there is a further subsequence along which $F_j\to F$ weakly and $\sigma_j\to\sigma\in[\underline{\sigma},S]$. The map $(s,y)\mapsto\phi_s(y)$ is uniformly continuous on $[\underline{\sigma},S]\times\mathbb{R}$, so $\sup_{z\in\mathbb{R}}|\phi_{\sigma_j}(x-z)-\phi_\sigma(x-z)|\to0$ for every $x\in\mathbb R$. Together with the weak convergence of $F_j$, applied to the bounded continuous function $z\mapsto\phi_\sigma(x-z)$, this gives $\lim_{j\to\infty}p_{F_j,\sigma_j}(x)= p_{F,\sigma}(x)$ for every $x\in\mathbb{R}$. By Scheff\'e's lemma, $p_{F_j,\sigma_j}\to p_{F,\sigma}$ in $L_1(\mu)$, so $P_{F_j,\sigma_j}\to P_{F,\sigma}$ weakly. Uniqueness of weak limits gives $P_{F,\sigma}=P_0$, that is, $p_{F,\sigma}=p_0$ $\mu$-almost everywhere. Since $h^2(p,q)\le\|p-q\|_{L_1(\mu)}$ for any two densities $p$ and $q$, we obtain $\lim_{j\to\infty}h(p_{F_j,\sigma_j},p_0)=0$ along the further subsequence. As every subsequence has such a further subsequence, $\lim_{j\to\infty}h(p_{F_j,\sigma_j},p_0)=0$ along the whole sequence.

    We now show that, for any $\varepsilon>0$, there exists $\delta>0$ such that
    \begin{equation}\label{eq:weak_in_hellinger}
        \{p\in\mathcal P_{\infty,\underline{\sigma},\infty}:d_w(P,P_0)<\delta\}\subseteq \{p\in\mathcal P_{\infty,\underline{\sigma},\infty}:h(p,p_0)<\varepsilon\}.
    \end{equation}
    If this were not the case for some $\varepsilon>0$, then for every $j\in\mathbb N$ there would exist $p_{F_j,\sigma_j}\in\mathcal P_{\infty,\underline{\sigma},\infty}$ with $d_w(P_{F_j,\sigma_j},P_0)<1/j$ and $h(p_{F_j,\sigma_j},p_0)\ge\varepsilon$, contradicting what we have just shown.

    Finally, fix $\varepsilon>0$ and let $\delta>0$ be as in \eqref{eq:weak_in_hellinger}. Since $\Pi(\{(F,\sigma)\in\mixspace:\sigma\ge\underline{\sigma}\})=1$, the posterior also assigns mass one to $\{(F,\sigma)\in\mixspace:\sigma\ge\underline{\sigma}\}$, and by \eqref{eq:weak_in_hellinger}
    \begin{align*}
        &\Pi(\{(F,\sigma)\in\mixspace:h(p_{F,\sigma},p_0)\ge\varepsilon\}\mid X_{1:n})\\
        &\qquad\le\Pi(\{(F,\sigma)\in\mixspace:d_w(P_{F,\sigma},P_0)\ge\delta\}\mid X_{1:n}).
    \end{align*}
    Since $\{Q\in\mathscr P(\mathbb R):d_w(Q,P_0)<\delta\}$ is a weak neighborhood of $P_0$ and $p_0$ lies in the KL support of $\Pi$, the right-hand side tends to zero $P_0^\infty$-almost surely by Lemma~\ref{lem:schwartz}.
\end{proof}

We next consider infinite Gaussian location mixture models with potentially full prior support for $\sigma$.

\begin{lemma}\label{lem:sigma_bounded}
     If $p_0$ is in the KL support of $\Pi$, there exists a constant $\Sigma >0$ such that, $P_0^\infty$-almost surely, $\lim_{n\to\infty}\Pi(\{(F,\sigma)\in\mixspace: \sigma>\overline{\sigma}\} \mid X_{1:n})=0$ for all $\overline{\sigma}\ge \Sigma$.
\end{lemma}

\begin{proof}
    Since $\lim_{k\to\infty}P_0((-k,k))=1$, we can choose $-\infty<a<b<\infty$ such that $c:=P_0((a,b))>0$. Let $\Sigma:=2(b-a)/(\sqrt{2\pi}\,c)$. Because $\sup_{x\in\mathbb R}p_{F,\sigma}(x)\leq (2\pi)^{-1/2}\sigma^{-1}$ for every $(F,\sigma)$, for all $\sigma\ge\Sigma$ and all $F\in\mathscr P(\mathbb R)$ we have
    \begin{equation*}
        P_{F,\sigma}((a,b)) = \int_a^b p_{F,\sigma}(x) \, \mathrm dx \le \frac{b - a}{\sqrt{2\pi}\,\sigma}\le\frac{c}{2}.
    \end{equation*}
    Let $U:=\{Q\in\mathscr P(\mathbb R):Q((a,b))>c/2\}$. By the portmanteau theorem, $Q\mapsto Q((a,b))$ is lower semicontinuous with respect to weak convergence, as $(a,b)$ is open, so $U$ is weakly open; moreover, $P_0\in U$. Hence $U$ is a weak neighborhood of $P_0$, and, for every $\overline{\sigma}\ge\Sigma$,
    \begin{align*}
        \{(F, \sigma)\in\mixspace : \sigma>\overline{\sigma}\}&\subseteq\{(F, \sigma)\in\mixspace : \sigma\ge\Sigma\}\\
        &\subseteq\{(F,\sigma)\in\mixspace:P_{F,\sigma}\in U^c\}.
    \end{align*}
    By Lemma~\ref{lem:schwartz}, the posterior probability of the rightmost set tends to zero $P_0^\infty$-almost surely, which yields the claim simultaneously for all $\overline{\sigma}\ge\Sigma$.
\end{proof}

\begin{lemma}\label{lem:log_moment}
    If $\int_{\mathbb R}\log(1+|x|)P_0(\mathrm dx)<\infty$, then $\int_{\mathbb R}(\log p_0(x))_-P_0(\mathrm dx)<\infty$.
\end{lemma}

\begin{proof}
    Let $q(x):=[\pi(1+x^2)]^{-1}$ denote the standard Cauchy density. For every $x\in\mathbb R$ with $p_0(x)>0$, the inequality $\log y\le y$ for $y>0$ gives
    \begin{equation*}
        -\log p_0(x)=-\log q(x)+\log\frac{q(x)}{p_0(x)}\le \log\big(\pi(1+x^2)\big)+\frac{q(x)}{p_0(x)}.
    \end{equation*}
    The right-hand side is positive, so it also bounds $(\log p_0(x))_-$. Since $P_0(\{y\in\mathbb R:p_0(y)>0\})=1$ and $\log(\pi(1+x^2))\le\log\pi+2\log(1+|x|)$, we obtain
    \begin{align*}
        \int_{\mathbb R}(\log p_0(x))_-P_0(\mathrm dx)&\le \log\pi+2\int_{\mathbb R}\log(1+|x|)P_0(\mathrm dx)\\
        &+\int_{\mathbb R}q(x)1_{\{y\in\mathbb R:p_0(y)>0\}}(x)\,\mu(\mathrm dx)<\infty.
    \end{align*}
\end{proof}

\begin{lemma}[\cite{vanderVaartWellner2023}, Theorem~\ref{thm:mixture_consistency_conjugate}.7.18]\label{lem:vdvaart_wellner}
    There exists a universal constant $K>0$ such that
    \begin{equation*}
        H_{[\,]}(\delta,\,\mathcal P_{M,s,S}, \,L_1(\mu)) \le K\frac{M}{s}\!\left[\log\!\left(\frac{MS}{s\delta}\right)\right]^2
    \end{equation*}
    for all $\delta\in(0,1/2)$, $M>e$ and $0<s< S<\infty$ with $s<1$.
\end{lemma}

\begin{lemma}\label{lem:single_scale}
    Let $\overline{\sigma}>1$ and $(\underline{\sigma}_n)_{n\in\mathbb N}\in(0,1)^{\mathbb N}$. Suppose that $\int_{\mathbb R}(\log p_0(x))_-P_0(\mathrm dx)<\infty$ and that there exists a positive sequence $(K_n)_{n\in\mathbb N}$ with $\lim_{n\to\infty}K_n=\infty$ satisfying \eqref{eq:Kn_tail} and \eqref{eq:Kn_entropy}. Let $\hat R_n:=\sup\{R_n(p_{F,\sigma}): F\in\mathscr P(\mathbb R),\ \sigma\in[\underline{\sigma}_n,\overline{\sigma}]\}$. Then $\hat R_n$ is a random variable and $\limsup_{n\to\infty} n^{-1}\log \hat R_n\le 0$ $P_0^\infty$-almost surely.
\end{lemma}

\begin{proof}
    Since the claim only concerns large $n$ and $K_n\to\infty$, we may assume that $K_n>e$ for all $n\in\mathbb N$. Recall that $\tau(K_n)=P_0(\{x\in\mathbb R:|x|>K_n\})$. We first record two consequences of \eqref{eq:Kn_entropy}. Since $K_n>e$ and $\underline{\sigma}_n<1$, we have $\log(K_n/\underline{\sigma}_n)>1$, so the numerator in \eqref{eq:Kn_entropy} is at least $K_n>1$. Hence $1/(n\underline{\sigma}_n)$ is bounded by the ratio in \eqref{eq:Kn_entropy}, which gives $n\underline{\sigma}_n\to\infty$. In particular, $\underline{\sigma}_n\ge 1/n$, and hence $\log(1/\underline{\sigma}_n)\le\log n$, for all large $n$.

    \emph{Measurability.} Fix $n$ and recall that $\mathscr P(\mathbb R)$ is endowed with the topology of weak convergence, which makes it separable and metrizable. Let $F_k\to F$ weakly and $\sigma_k\to\sigma$ as $k\to\infty$, where $F_k,F\in\mathscr P(\mathbb R)$ and $\sigma_k,\sigma\in[\underline{\sigma}_n,\overline{\sigma}]$ for all $k\in\mathbb N$. The function $(s,y)\mapsto\phi_s(y)$ is continuous on $[\underline{\sigma}_n,\overline{\sigma}]\times\mathbb R$ and satisfies $\sup_{s\in[\underline{\sigma}_n,\overline{\sigma}]}\phi_s(y)\to0$ as $|y|\to\infty$, so it is uniformly continuous. Hence, for every $x\in\mathbb R$,
    \begin{align*}
        |p_{F_k,\sigma_k}(x)-p_{F,\sigma}(x)|&\le\sup_{z\in\mathbb R}|\phi_{\sigma_k}(x-z)-\phi_{\sigma}(x-z)|\\
        &\quad+\left|\int_{\mathbb R}\phi_\sigma(x-z)\,F_k(\mathrm dz)-\int_{\mathbb R}\phi_\sigma(x-z)\,F(\mathrm dz)\right|,
    \end{align*}
    and both terms vanish as $k\to \infty$, the first by uniform continuity and the second because $z\mapsto\phi_\sigma(x-z)$ is bounded and continuous. Consequently, whenever $p_0(X_i)>0$ for all $i\le n$, the map $(F,\sigma)\mapsto R_n(p_{F,\sigma})$ is continuous on $\mathscr P(\mathbb R)\times[\underline{\sigma}_n,\overline{\sigma}]$. Let $\mathcal D_n$ be a countable dense subset of this space. Then $\hat R_n=\sup_{(F,\sigma)\in\mathcal D_n}R_n(p_{F,\sigma})$, which in particular shows that $\hat R_n$ is a well-defined random variable as a function of $X_{1:n}$.

    \emph{Truncation of far components.} Fix $\vartheta\in\{1/k:k\in\mathbb N,\,k\ge5\}$, so that $\vartheta\in(0,1/4)$, and define $I_n:=[-K_n,K_n]$, $\tau_n:=\tau(K_n)$, $L_n:=\overline{\sigma}[2\log(2K_n/(\vartheta\underline{\sigma}_n))]^{1/2}$ and $M_n':=K_n+L_n$. Since $2K_n/(\vartheta\underline{\sigma}_n)>1$, $L_n$ is well defined and positive, and $M_n'>e$. Let $x\in I_n$, $|z|>M_n'$ and $\sigma\in[\underline{\sigma}_n,\overline{\sigma}]$. Then $|x-z|\ge|z|-|x|>M_n'-K_n=L_n$, so
    \begin{align*}
        \phi_\sigma(x-z)\le\frac{1}{\sqrt{2\pi}\,\underline{\sigma}_n}\exp\!\left(-\frac{L_n^2}{2\overline{\sigma}^2}\right) =\frac{1}{\sqrt{2\pi}\,\underline{\sigma}_n}\cdot\frac{\vartheta\underline{\sigma}_n}{2K_n}\le\frac{\vartheta}{2K_n}.
    \end{align*}
    Therefore, for every $F\in\mathscr P(\mathbb R)$, every $\sigma\in[\underline{\sigma}_n,\overline{\sigma}]$ and every $x\in I_n$,
    \begin{equation}\label{eq:far_components}
        p_{F,\sigma}(x)\le\int_{[-M_n',M_n']}\phi_\sigma(x-z)\,F(\mathrm dz)+\frac{\vartheta}{2K_n}.
    \end{equation}

    \emph{Upper envelopes from brackets.} Let $B_n:=N_{[\,]}(\vartheta,\mathcal P_{M_n',\underline{\sigma}_n,\overline{\sigma}},L_1(\mu))$, and let $\{(\ell_j,u_j):j=1,\ldots, B_n \}$ be a corresponding minimal family of brackets. Let $\mathcal J_n$ be the (nonempty) set of indices $j$ whose bracket contains at least one element of $\mathcal P_{M_n',\underline{\sigma}_n,\overline{\sigma}}$. For $j\in\mathcal J_n$, pick $p\in\mathcal P_{M_n',\underline{\sigma}_n,\overline{\sigma}}$ with $\ell_j\le p\le u_j$ $\mu$-almost everywhere. Then $u_j\ge0$ $\mu$-almost everywhere, so we may replace $u_j$ by $\max\{u_j,0\}$ without affecting the bracket. Moreover,
    \begin{equation*}
        \int_{\mathbb R}u_j(x)\,\mu(\mathrm dx)\le\int_{\mathbb R}\ell_j(x)\,\mu(\mathrm dx)+\vartheta\le\int_{\mathbb R}p(x)\,\mu(\mathrm dx)+\vartheta=1+\vartheta .
    \end{equation*}
    For $j\in\mathcal J_n$ and $x\in\mathbb R$, define $v_j(x):=(u_j(x)+\vartheta/(2K_n))1_{I_n}(x)$. Since $u_j\ge0$,
    \begin{equation}\label{eq:vj_integral}
        \int_{\mathbb R}v_j(x)\,\mu(\mathrm dx)\le\int_{\mathbb R}u_j(x)\,\mu(\mathrm dx)+2K_n\frac{\vartheta}{2K_n}\le1+2\vartheta .
    \end{equation}
    We claim that, for every $F\in\mathscr P(\mathbb R)$ and $\sigma\in[\underline{\sigma}_n,\overline{\sigma}]$, there exists $j\in\mathcal J_n$ such that $p_{F,\sigma}1_{I_n}\le v_j$ $\mu$-almost everywhere. Let $m:=F([-M_n',M_n'])$. If $m=0$, \eqref{eq:far_components} gives $p_{F,\sigma}\le\vartheta/(2K_n)\le v_j$ on $I_n$ for any $j\in\mathcal J_n$. If $m>0$, let $\widetilde F(\cdot):=m^{-1}F(\,\cdot\,\cap[-M_n',M_n'])\in\mathcal F(M_n')$. Then
    \begin{equation*}
        \int_{[-M_n',M_n']}\phi_\sigma(x-z)\,F(\mathrm dz)=mp_{\widetilde F,\sigma}(x)\le p_{\widetilde F,\sigma}(x).
    \end{equation*}
    Since $p_{\widetilde F,\sigma}\in\mathcal P_{M_n',\underline{\sigma}_n,\overline{\sigma}}$, there is $j\in\mathcal J_n$ with $p_{\widetilde F,\sigma}\le u_j$ $\mu$-almost everywhere, and the claim follows from \eqref{eq:far_components}.

    \emph{Decomposition of the log-likelihood ratio.} Let $\Omega_0$ be the event on which both of the following hold: $p_0(X_i)>0$ for all $i\in\mathbb N$; and, for every $n$, every $\vartheta$ in the countable set above, every $(F,\sigma)\in\mathcal D_n$ and every $j\in\mathcal J_n$ such that $p_{F,\sigma}1_{I_n}\le v_j$ $\mu$-almost everywhere, we have $p_{F,\sigma}(X_i)\le v_j(X_i)$ for all $i\le n$ with $X_i\in I_n$. Each of these countably many requirements fails only if some $X_i$ falls in a $\mu$-null set. Since $P_0\ll\mu$, we get $P_0^\infty(\Omega_0)=1$; hence, from now on, we work on $\Omega_0$. For $j\in\mathcal J_n$, define $r_j(x):=v_j(x)/p_0(x)$ if $x\in I_n$ and $p_0(x)>0$, and $r_j(x):=1$ otherwise. Let $W_j:=\prod_{i=1}^n r_j(X_i)$ and $N_n:=\sum_{i=1}^n1_{I_n^c}(X_i)$. Take $(F,\sigma)\in\mathcal D_n$ and the corresponding $j\in\mathcal J_n$ from the claim above. On $\Omega_0$, we have $p_{F,\sigma}(X_i)/p_0(X_i)\le r_j(X_i)$ whenever $X_i\in I_n$. Whenever $X_i\in I_n^c$, we use $p_{F,\sigma}\le(\sqrt{2\pi}\,\underline{\sigma}_n)^{-1}\le\underline{\sigma}_n^{-1}$, together with $r_j(X_i)=1$ and $-\log p_0(X_i)\le(\log p_0(X_i))_-$. Combining these bounds with the countable reduction above, we obtain
    \begin{align}\label{eq:loglik_decomposition}
         n^{-1}\log\hat R_n & \le n^{-1}\log\max_{j\in\mathcal J_n}W_j \;+\; \frac{N_n}{n}\log\frac{1}{\underline{\sigma}_n} \; +\; n^{-1}\sum_{i=1}^n1_{I_n^c}(X_i)\big(\log p_0(X_i)\big)_- .
    \end{align}
    We now show that the limits superior of the three terms on the right-hand side are bounded by $4\vartheta$, $0$ and $0$, respectively.

    \emph{First term.} By \eqref{eq:vj_integral}, for every $j\in\mathcal J_n$,
    \begin{align*}
        \mathbb E_{P_0}[r_j(X_1)]&=\int_{I_n}v_j(x)1_{\{y\in\mathbb R:p_0(y)>0\}}(x)\,\mu(\mathrm dx)+\tau_n \le1+2\vartheta+\tau_n .
    \end{align*}
    By independence, $\mathbb E_{P_0^n}[W_j]\le(1+2\vartheta+\tau_n)^n\le e^{n(2\vartheta+\tau_n)}$. Markov's inequality and a union bound give
    \begin{equation}\label{eq:entropy_union_bound}
        P_0^n\!\left(\max_{j\in\mathcal J_n}W_j\ge e^{4\vartheta n}\right)\le\exp\big(\log B_n+n(2\vartheta+\tau_n)-4\vartheta n\big).
    \end{equation}
    By Lemma~\ref{lem:vdvaart_wellner}, which applies because $\vartheta<1/2$, $M_n'>e$ and $\underline{\sigma}_n<1<\overline{\sigma}$, we have
    \begin{equation*}
        \log B_n\le K\frac{M_n'}{\underline{\sigma}_n}\left[\log\!\left(\frac{M_n'\overline{\sigma}}{\vartheta\underline{\sigma}_n}\right)\right]^2 .
    \end{equation*}
    We bound this in terms of $\lambda_n:=\log(K_n/\underline{\sigma}_n)>1$. Let $c_\vartheta:=\overline{\sigma}\,[2\log(2/\vartheta)+2]^{1/2}$. Since $\lambda_n>1$,
    \begin{equation*}
        L_n=\overline{\sigma}\,[2\log(2/\vartheta)+2\lambda_n]^{1/2}\le c_\vartheta\lambda_n^{1/2},
    \end{equation*}
    so $M_n'\le K_n+c_\vartheta\lambda_n^{1/2}$. Using $K_n>1$ and $\lambda_n>1$ again, we get $M_n'/K_n\le1+c_\vartheta\lambda_n^{1/2}\le(1+c_\vartheta)\lambda_n$, and hence
    \begin{align*}
        0<\log\!\left(\frac{M_n'\overline{\sigma}}{\vartheta\underline{\sigma}_n}\right)&=\log\frac{M_n'}{K_n}+\log\frac{\overline{\sigma}}{\vartheta}+\lambda_n\\
        &\le\log(1+c_\vartheta)+\log\lambda_n+\left|\log\frac{\overline{\sigma}}{\vartheta}\right|+\lambda_n\le a_\vartheta\lambda_n,
    \end{align*}
    where $a_\vartheta:=\log(1+c_\vartheta)+|\log(\overline{\sigma}/\vartheta)|+2$. It follows that
    \begin{equation*}
        \frac{\log B_n}{n}\le K a_\vartheta^2\max\{1,c_\vartheta\}\,\frac{\big[K_n+\lambda_n^{1/2}\big]\lambda_n^2}{n\underline{\sigma}_n}\to0
    \end{equation*}
    by \eqref{eq:Kn_entropy}. Moreover, $\tau_n\to0$ because $K_n\to\infty$. Hence, for all large $n$, $\log B_n\le n\vartheta/2$ and $\tau_n\le\vartheta/2$, so the right-hand side of \eqref{eq:entropy_union_bound} is at most $e^{-n\vartheta}$. This is summable in $n$, and the first Borel--Cantelli lemma yields $\limsup_{n\to\infty} n^{-1}\log\max_{j\in\mathcal J_n}W_j\le4\vartheta$ $P_0^\infty$-almost surely.

    \emph{Second term.} Fix $\eta>0$ and let $k_n:=\lceil\eta n/\log(1/\underline{\sigma}_n)\rceil$. Recall that $\log(1/\underline{\sigma}_n)>0$ for all $n$ and $\log(1/\underline{\sigma}_n)\le\log n$ for all large $n$, so $k_n\ge\eta n/\log n$ for all large $n$. The event $\{N_n\ge k_n\}$ is empty if $k_n>n$. Otherwise, on this event there is a set $\mathcal I\subseteq\{1,\ldots,n\}$ with $|\mathcal I|=k_n$ such that $X_i\in I_n^c$ for all $i\in \mathcal I$. Since $P_0(I_n^c)=\tau_n$, a union bound over the $\binom{n}{k_n}$ such sets and independence give
    \begin{equation*}
        P_0^n(N_n\ge k_n)\le\binom{n}{k_n}\tau_n^{k_n}\le\left(\frac{en\tau_n}{k_n}\right)^{k_n}.
    \end{equation*}
    Since $n\tau_n/k_n\le\tau_n\log(1/\underline{\sigma}_n)/\eta\to0$ by \eqref{eq:Kn_tail}, we have $en\tau_n/k_n\le1/2$ for all large $n$, and hence $P_0^n(N_n\ge k_n)\le2^{-\eta n/\log n}\le n^{-2}$ for all large $n$. The first Borel--Cantelli lemma implies that, $P_0^\infty$-almost surely, $N_n<k_n$ for all large $n$, and then
    \begin{equation*}
        \frac{N_n}{n}\log\frac1{\underline{\sigma}_n}\le\frac{k_n}{n}\log\frac1{\underline{\sigma}_n}\le\eta+\frac{\log(1/\underline{\sigma}_n)}{n}\le\eta+\frac{\log n}{n}.
    \end{equation*}
    Letting $\eta\downarrow0$ along a countable sequence, the second term in \eqref{eq:loglik_decomposition} tends to zero $P_0^\infty$-almost surely.

    \emph{Third term.} Fix $k\in\mathbb N$. Since $K_n\to\infty$, we have $I_n^c\subseteq\{y\in\mathbb R:|y|>k\}$ for all large $n$. Hence, for all large $n$, the third term in \eqref{eq:loglik_decomposition} is bounded by
    \begin{equation*}
        \frac1n\sum_{i=1}^n1_{\{y\in\mathbb R:|y|>k\}}(X_i)\big(\log p_0(X_i)\big)_-.
    \end{equation*}
    Since $\int_{\mathbb R}(\log p_0(x))_-P_0(\mathrm dx)<\infty$, the strong law of large numbers implies that the latter converges $P_0^\infty$-almost surely to $\mathbb E_{P_0}[1_{\{y\in\mathbb R:|y|>k\}}(X_1)(\log p_0(X_1))_-]$, which tends to zero as $k\to\infty$ by dominated convergence. Therefore, the third term in \eqref{eq:loglik_decomposition} is bounded by
    \begin{equation*}
        \mathbb E_{P_0}[1_{\{y\in\mathbb R:|y|>k\}}(X_1)(\log p_0(X_1))_-] + \frac{1}{k}
    \end{equation*}
    for all large $n$ $P_0^\infty$-almost surely. Intersecting these probability-one events over $k\in\mathbb N$ shows that the third term tends to zero $P_0^\infty$-almost surely.

    \emph{Conclusion.} Combining the three bounds with \eqref{eq:loglik_decomposition} gives $\limsup_{n\to\infty}n^{-1}\log\hat R_n\le4\vartheta$ $P_0^\infty$-almost surely, for every $\vartheta\in\{1/k:k\in\mathbb N,\,k\ge5\}$. Intersecting over this countable set completes the proof.
\end{proof}

\begin{proof}[Proof of Theorem~\ref{thm:mixture_consistency_truncated}]
    Let $\Sigma$ be as in Lemma~\ref{lem:sigma_bounded} and set $\overline{\sigma}:=\max\{\Sigma,2\}>1$, so that $\underline{\sigma}_n<1<\overline{\sigma}$. Let $\mathcal T_n:=\{(F,\sigma)\in\mixspace:\sigma\in[\underline{\sigma}_n,\overline{\sigma}]\}$, so that $p_{F,\sigma}\in\mathcal P_n$ for all $(F,\sigma)\in\mathcal T_n$. We verify the two defining properties of a Bayesian sieve (Definition~\ref{def:bayesian_sieve}).

    First, we have
    \begin{align*}
        \Pi(\mathcal P_n\mid X_{1:n})&\ge\Pi(\mathcal T_n\mid X_{1:n})\\
        &\ge1-\Pi(\{(F,\sigma)\in\mixspace:\sigma<\underline{\sigma}_n\}\mid X_{1:n})\\
        &\quad-\Pi(\{(F,\sigma)\in\mixspace:\sigma>\overline{\sigma}\}\mid X_{1:n}),
    \end{align*}
    and the last two terms tend to zero $P_0^\infty$-almost surely, by the $\underline{\sigma}_n$-concentration of the posterior and by Lemma~\ref{lem:sigma_bounded} respectively. Hence $\lim_{n\to\infty}\Pi(\mathcal P_n\mid X_{1:n})=1$ $P_0^\infty$-almost surely.

    Second, since $\sup_{p\in\mathcal P_n}R_n(p)=\hat R_n$, with $\hat R_n$ as in Lemma~\ref{lem:single_scale}, that lemma (applied with the present $\overline{\sigma}$) yields
    \begin{equation*}
        \limsup_{n\to\infty}\sup_{p\in\mathcal P_n}n^{-1}\log R_n(p)\le0
    \end{equation*}
    $P_0^\infty$-almost surely.

    Hence $(\mathcal P_n)_{n\in\mathbb N}$ is a Bayesian sieve under $P_0$, and Hellinger consistency follows from Theorem~\ref{thm:abstract_bayesian_sieve}. (With the abuse of notation of Section~\ref{sec:notation}, the proof of Theorem~\ref{thm:abstract_bayesian_sieve} in Section~\ref{sec:S_general} goes through verbatim with $\mathcal T_n$ in place of $\mathcal P_n$.)
\end{proof}

\begin{proof}[Proof of Theorem~\ref{thm:consistency_mixtures_general}]
We prove each statement separately.

    \emph{First statement.} By Lemma~\ref{lem:log_moment}, $\int_{\mathbb R}(\log p_0(x))_-P_0(\mathrm dx)<\infty$. Fix $r'\in(r,1)$. Since $cn^{-r}/(2n)^{-r'}=c\,2^{r'}n^{r'-r}\to\infty$, we have $\underline{\sigma}_n\ge cn^{-r}>(2n)^{-r'}$ for all large $n$. Define $\underline{\sigma}_n':=\min\{\underline{\sigma}_n,(2n)^{-r'}\}\in(0,1)$. Since $\underline{\sigma}_n'\le\underline{\sigma}_n$, the posterior is also $\underline{\sigma}_n'$-concentrating. Moreover, for all large $n$,
    \begin{equation*}
        \underline{\sigma}_n'=(2n)^{-r'},\qquad n\underline{\sigma}_n'=2^{-r'}n^{1-r'},\qquad \log(1/\underline{\sigma}_n')=r'\log(2n).
    \end{equation*}
    Let $K_n:=e+(n\underline{\sigma}_n')^{1/2}$, so that $K_n\to\infty$. We show that \eqref{eq:Kn_tail} and \eqref{eq:Kn_entropy} hold with $(\underline{\sigma}_n')_{n\in\mathbb N}$ in place of $(\underline{\sigma}_n)_{n\in\mathbb N}$; the conclusion then follows from Theorem~\ref{thm:mixture_consistency_truncated}.

    We start with \eqref{eq:Kn_tail}. For every $x\ge0$, we have $\log(1+|y|)\ge\log(1+x)$ for all $y\in\mathbb R$ with $|y|>x$, so
    \begin{equation*}
        \tau(x)\log(1+x)\le\int_{\mathbb R}\log(1+|y|)1_{\{z\in\mathbb R:|z|>x\}}(y)P_0(\mathrm dy).
    \end{equation*}
    The integrand on the right-hand side is dominated by the $P_0$-integrable function $y\mapsto\log(1+|y|)$ and converges to zero pointwise as $x\to\infty$. By dominated convergence, $\tau(x)\log(1+x)\to0$ as $x\to\infty$, and in particular $\tau(K_n)\log(1+K_n)\to0$. Next, since $K_n\ge(n\underline{\sigma}_n')^{1/2}$, for all large $n$
    \begin{equation*}
        \log(1+K_n)\ge\tfrac12\log(n\underline{\sigma}_n')=\tfrac12\big[(1-r')\log n-r'\log2\big]\ge\tfrac{1-r'}{4}\log n,
    \end{equation*}
    while $\log(1/\underline{\sigma}_n')=r'\log(2n)\le2r'\log n$. Hence, for all large $n$,
    \begin{equation*}
        \tau(K_n)\log(1/\underline{\sigma}_n')\le\frac{8r'}{1-r'}\,\tau(K_n)\log(1+K_n)\to0,
    \end{equation*}
    which corresponds to \eqref{eq:Kn_tail}.

    We now verify \eqref{eq:Kn_entropy}. For all large $n$, we have $n\underline{\sigma}_n'\le n$ and $\underline{\sigma}_n'\ge1/(2n)$, so $K_n/\underline{\sigma}_n'\le(e+n^{1/2})\,2n\le n^2$. Thus $\log(K_n/\underline{\sigma}_n')\le2\log n$, and therefore
    \begin{align*}
        &\big[K_n+\log^{1/2}(K_n/\underline{\sigma}_n')\big]\log^2(K_n/\underline{\sigma}_n')\\
        &\qquad\le\big[e+(2\log n)^{1/2}+(n\underline{\sigma}_n')^{1/2}\big]\,4\log^2n .
    \end{align*}
    Dividing by $n\underline{\sigma}_n'=2^{-r'}n^{1-r'}$, the ratio in \eqref{eq:Kn_entropy} is at most
    \begin{equation*}
        4\left[\frac{2^{r'}\big(e+(2\log n)^{1/2}\big)}{n^{1-r'}}+\frac{2^{r'/2}}{n^{(1-r')/2}}\right]\log^2n\to0
    \end{equation*}
    as $n\to\infty$, since $1-r'>0$. This corresponds to \eqref{eq:Kn_entropy}, and the first statement is proved.

    \emph{Second statement.} By \eqref{eq:prior_sigma} and Lemma~\ref{lem:prior_mass}, applied with $\mathcal C_n:=\{(F,\sigma)\in\mixspace:\sigma<c_1n^{-r}\}$, we have $\lim_{n\to\infty}\Pi(\mathcal C_n\mid X_{1:n})=0$ $P_0^\infty$-almost surely. Let $\underline{\sigma}_n:=\min\{c_1n^{-r},1/2\}\in(0,1)$. Since $\{(F,\sigma)\in\mixspace:\sigma<\underline{\sigma}_n\}\subseteq\mathcal C_n$, the posterior is $\underline{\sigma}_n$-concentrating, and $\underline{\sigma}_n=c_1n^{-r}$ for all large $n$. The second statement thus follows from the first one with $c:=c_1$.
\end{proof}

\begin{proof}[Proof of Theorem~\ref{thm:mixture_consistency_gamma}]
    Since $\sigma<n^{-1/2}$ if and only if $\sigma^{-2}>n$, and $\sigma^{-2}\sim\mathrm{Gamma}(a,b)$ under $\Pi$, Markov's inequality applied to $e^{b\sigma^{-2}/2}$ gives
    \begin{align*}
        \Pi(\{(F,\sigma)\in\mixspace:\sigma<n^{-1/2}\})&\le e^{-bn/2}\int_{0}^\infty e^{b\lambda/2}\,\frac{b^a\lambda^{a-1}e^{-b\lambda}}{\Gamma(a)}\,\mathrm d\lambda\\
        &=2^ae^{-bn/2}.
    \end{align*}
    Hence \eqref{eq:prior_sigma} holds with $c_1=1$, $r=1/2$, $c_2=2^a$ and $c_3=b/2$, and the result follows from the second statement of Theorem~\ref{thm:consistency_mixtures_general}.
\end{proof}

\begin{proof}[Proof of Theorem~\ref{thm:mixture_consistency_conjugate}]
    Write $\lambda:=\sigma^{-2}$ and $G_\lambda:=N(\mu_0,(\kappa_0\lambda)^{-1})$, and let $\mathscr C_n$ denote the set of partitions of $\{1,\ldots,n\}$. By the representation of the marginal likelihood of Dirichlet process mixtures \citep{lo1984class,lijoi2010models}, for every $\lambda>0$ we have
    \begin{align*}
        L_n(\lambda)&:=\int_{\mathscr P(\mathbb R)}\prod_{i=1}^np_{F,\lambda^{-1/2}}(X_i)\,\mathrm{DP}_{\alpha,G_\lambda}(\mathrm dF)\\
        &=\sum_{\mathcal C\in\mathscr C_n}\pi_n(\mathcal C)\prod_{C\in\mathcal C}\int_{\mathbb R}\prod_{i\in C}\phi_{\lambda^{-1/2}}(X_i-\theta)\,G_\lambda(\mathrm d\theta),
    \end{align*}
    where $\mathrm{DP}_{\alpha,G_\lambda}$ is the law of $\mathrm{DP}(\alpha,G_\lambda)$ and $\pi_n(\mathcal C):=\alpha^{|\mathcal C|}\prod_{C\in\mathcal C}(|C|-1)!/\prod_{i=0}^{n-1}(\alpha+i)>0$ is the associated EPPF, with $|\mathcal C|$ the number of blocks of $\mathcal C$ and $|C|$ the cardinality of a block $C$. For each block $C$, let $\bar X_C:=|C|^{-1}\sum_{i\in C}X_i$ and
    \begin{equation*}
        S_C:=\sum_{i\in C}(X_i-\bar X_C)^2+\frac{\kappa_0|C|}{\kappa_0+|C|}(\bar X_C-\mu_0)^2 .
    \end{equation*}
    Completing the square in $\theta$ shows that
    \begin{equation*}
        \int_{\mathbb R}\prod_{i\in C}\phi_{\lambda^{-1/2}}(X_i-\theta)\,G_\lambda(\mathrm d\theta) =\!\left(\frac{\kappa_0}{\kappa_0+|C|}\right)^{1/2}\!\left(\frac{\lambda}{2\pi}\right)^{|C|/2}e^{-\lambda S_C/2}
    \end{equation*}
    for every block $C$. Thus
    \begin{equation*}
        L_n(\lambda)=(2\pi)^{-n/2}\sum_{\mathcal C\in\mathscr C_n}w_{\mathcal C}\,\lambda^{n/2}e^{-\lambda S_{\mathcal C}/2},
    \end{equation*}
    where
    \begin{equation*}
        S_{\mathcal C}:=\sum_{C\in\mathcal C}S_C,\qquad w_{\mathcal C}:=\pi_n(\mathcal C)\prod_{C\in\mathcal C}\left(\frac{\kappa_0}{\kappa_0+|C|}\right)^{1/2}.
    \end{equation*}

    We now bound $\min_{\mathcal C\in\mathscr C_n}S_{\mathcal C}$ from below. Fix $\mathcal C\in\mathscr C_n$, let $D_n:=\max_{i\le n}|X_i-\mu_0|$, which is attained at some $i^*$, and let $C\in\mathcal C$ be the block containing $i^*$. Since all summands defining $S_{\mathcal C}$ are nonnegative, $S_{\mathcal C}\ge S_C$, and it suffices to bound $S_C$ from below. If $|\bar X_C-\mu_0|\ge D_n/2$, then dropping the within-block sum of squares and using that $m\mapsto\kappa_0m/(\kappa_0+m)$ is increasing on $[1,\infty)$ yields
    \begin{equation*}
        S_C\ge\frac{\kappa_0|C|}{\kappa_0+|C|}(\bar X_C-\mu_0)^2\ge\frac{\kappa_0}{\kappa_0+1}\cdot\frac{D_n^2}{4}.
    \end{equation*}
    Otherwise, $|\bar X_C-\mu_0|<D_n/2$, so that, by the reverse triangle inequality, $|X_{i^*}-\bar X_C|\ge|X_{i^*}-\mu_0|-|\bar X_C-\mu_0|>D_n/2$; retaining only the $i^*$-th summand of the within-block sum of squares then yields
    \begin{equation*}
        S_C\ge(X_{i^*}-\bar X_C)^2>\frac{D_n^2}{4}.
    \end{equation*}
    Because $\kappa_0/(\kappa_0+1)<1$, in both cases $S_{\mathcal C}\ge s_n:=\kappa_0D_n^2/(4(\kappa_0+1))$. As $\mathcal C$ was arbitrary, the lower bound holds for $\min_{\mathcal C\in\mathscr C_n}S_{\mathcal C}$ as well. Since $P_0$ has a density, there exists $\ell>0$ with $q:=P_0(\{x\in\mathbb R:|x-\mu_0|\ge \ell\})>0$; as $\sum_{n\in\mathbb N}P_0^\infty(D_n<\ell)=\sum_{n\in\mathbb N}(1-q)^n<\infty$, the first Borel--Cantelli lemma implies that $s_n\ge s:=\kappa_0\ell^2/(4(\kappa_0+1))$ for all large $n$ holds $P_0^\infty$-almost surely. We work on this event from now on.

    For $T\ge0$, let $Z_{\mathcal C}(T):=\int_{(T,\infty)}\lambda^{n/2}e^{-\lambda S_{\mathcal C}/2}\,\nu(\mathrm d\lambda)$, which is finite because $S_{\mathcal C}>0$, and positive for $T=0$ because $\nu$ has full support on $(0,\infty)$. By \eqref{eq:posterior} and the Fubini--Tonelli theorem,
    \begin{align*}
        \Pi(\{(F,\sigma)\in\mixspace:\sigma<T^{-1/2}\}\mid X_{1:n}) & =\frac{\sum_{\mathcal C\in\mathscr C_n}w_{\mathcal C}Z_{\mathcal C}(T)}{\sum_{\mathcal C\in\mathscr C_n}w_{\mathcal C}Z_{\mathcal C}(0)}\\
        &\le\max_{\mathcal C\in\mathscr C_n}\frac{Z_{\mathcal C}(T)}{Z_{\mathcal C}(0)} .
    \end{align*}
    Fix $\mathcal C$, write $S:=S_{\mathcal C}$, and let $T\ge\max\{n/s,2\}$. Since $\lambda\mapsto\lambda^{n/2}e^{-\lambda S/2}$ is non-increasing on $[n/S,\infty)\supseteq[T,\infty)$, we have $Z_{\mathcal C}(T)\le T^{n/2}e^{-TS/2}$, while $Z_{\mathcal C}(0)\ge\nu([1,2])\,e^{-S}$. Hence, using $T/2-1\ge0$ and $S\ge\min_{\mathcal C'\in\mathscr C_n}S_{\mathcal C'}\ge  s$,
    \begin{equation*}
        \frac{Z_{\mathcal C}(T)}{Z_{\mathcal C}(0)}\le\frac{1}{\nu([1,2])}\exp\!\left[\frac n2\log T-s\left(\frac T2-1\right)\right].
    \end{equation*}
    Taking $T:=n^{3/2}$, which satisfies $T\ge\max\{n/s,2\}$ for all large $n$, the right-hand side tends to zero. Therefore, with $\underline\sigma_1:=1/2$ and $\underline\sigma_n:=n^{-3/4}$ for $n\ge2$, the posterior is $\underline\sigma_n$-concentrating (Definition~\ref{def:post_sigma}), and the result follows from the first statement of Theorem~\ref{thm:consistency_mixtures_general} with $c=1$ and $r=3/4$.
\end{proof}

\bibliographystyle{agsm}
\bibliography{arxiv}

\end{document}